\documentclass[a4paper,11pt,reqno,oneside]{amsart}
\usepackage{booktabs}
\usepackage{amsmath,amssymb,amsthm,mathtools}
\usepackage{enumitem,xcolor}
\usepackage[scale=0.75,hcentering]{geometry}
\usepackage{cite,xurl,microtype,aliascnt,hyperref}
\usepackage[capitalize,nameinlink,noabbrev]{cleveref}
\makeatletter
\@ifundefined{subjclassname@2020}{\@namedef{subjclassname@2020}{%
\textup{2020} Mathematics Subject Classification}}{}
\makeatother
\definecolor{cobalt}{rgb}{0.0,0.28,0.67}
\hypersetup{bookmarksopen=true,
pdftitle={Generic Equality of Symmetric and Partially Symmetric Ranks for Third-Order Complex Symmetric Tensors},
pdfauthor={Jianze Li},
pdfsubject={Generic Equality of Symmetric and Partially Symmetric Ranks for Third-Order Complex Symmetric Tensors},
pdfkeywords={Comon's conjecture, symmetric tensor rank, partially symmetric rank, generic Waring rank, simultaneous Waring rank, cubic forms, first prolongations},
colorlinks=true,linkcolor=cobalt,citecolor=cobalt,urlcolor=cobalt}
\theoremstyle{plain}
\newtheorem{theorem}{Theorem}[section]
\newaliascnt{proposition}{theorem}
\newtheorem{proposition}[proposition]{Proposition}
\aliascntresetthe{proposition}
\newaliascnt{lemma}{theorem}
\newtheorem{lemma}[lemma]{Lemma}
\aliascntresetthe{lemma}
\newaliascnt{corollary}{theorem}

\aliascntresetthe{corollary}
\newaliascnt{problem}{theorem}

\aliascntresetthe{problem}
\theoremstyle{remark}

\crefname{theorem}{Theorem}{Theorems}
\crefname{proposition}{Proposition}{Propositions}
\crefname{lemma}{Lemma}{Lemmas}
\crefname{corollary}{Corollary}{Corollaries}
\crefname{problem}{Open Problem}{Open Problems}
\newcommand{\tens}[1]{\boldsymbol{#1}}
\newcommand{\matr}[1]{\boldsymbol{#1}}
\newcommand{\vect}[1]{\boldsymbol{#1}}
\newcommand{\set}[1]{\mathcal{#1}}
\newcommand{\eqdef}{\mathrel{\triangleq}}
\newcommand{\RR}{\mathbb{R}}
\newcommand{\CC}{\mathbb{C}}
\newcommand{\rk}{r}
\DeclareMathOperator{\rank}{\mathsf{rank}}
\DeclareMathOperator{\Sym}{\mathsf{Sym}}
\DeclareMathOperator{\Span}{\mathsf{span}}
\DeclareMathOperator{\codim}{\mathsf{codim}}
\numberwithin{equation}{section}
\allowdisplaybreaks[2]
\setlist[enumerate]{label=\textup{(\roman*)},leftmargin=*}
\newcommand{\PP}{\mathbb P}
\title[Generic Equality of Symmetric and Partially Symmetric Ranks]
{Generic Equality of Symmetric and Partially Symmetric Ranks for Third-Order Complex Symmetric Tensors}
\author{Jianze Li}
\address{School of Science, Sun Yat-sen University, Shenzhen, Guangdong, China}
\email{lijianze@mail.sysu.edu.cn}
\date{\today}

\begin{document}
\begin{abstract}
For a complex symmetric tensor $\tens{S}\in\Sym^3(\CC^n)$, the symmetric
rank is the least number of cubes $\vect{a}\otimes\vect{a}\otimes\vect{a}$ whose sum is
$\tens{S}$. The partially symmetric rank is the corresponding minimum
for summands of the form $\vect{a}\otimes\vect{a}\otimes\vect{b}$.
For every $n\ge1$, we prove that the two ranks coincide on a nonempty Zariski open subset of $\Sym^3(\CC^n)$.
\end{abstract}
\maketitle

\section{Introduction}\label{sec:introduction}
\subsection{A partially symmetric variant of Comon's conjecture}

Let $\set{A}_1,\set{A}_2,\set{A}_3$ be finite-dimensional complex vector
spaces. The \emph{canonical polyadic (CP) rank} of a tensor
$\tens{T}\in\set{A}_1\otimes\set{A}_2\otimes\set{A}_3$, denoted by
$\rk(\tens{T})$, is the least number of \emph{simple tensors}
$\vect{a}^{(1)}\otimes\vect{a}^{(2)}\otimes\vect{a}^{(3)}$, with
$\vect{a}^{(j)}\in\set{A}_j$, whose sum is $\tens{T}$
\cite[Definition~4.1]{comon2008symmetric}.
This notion goes back to Hitchcock \cite{hitchcock1927expression}.
Kruskal gave sufficient conditions for uniqueness of such decompositions
\cite{kruskal1977three}.
For a finite-dimensional complex vector space $\set{A}$, write $\Sym^3(\set{A})$
for the subspace of $\set{A}^{\otimes3}$ fixed by every permutation of the three
modes. Its elements are the \emph{third-order symmetric tensors}. The \emph{symmetric rank} of
$\tens{S}\in\Sym^3(\set{A})$, denoted by $s(\tens{S})$, is the least
number of cubes $\vect{a}\otimes\vect{a}\otimes\vect{a}$ whose sum is $\tens{S}$
\cite[Definitions~3.1 and~4.1]{comon2008symmetric}.
The cubic form associated with $\tens{S}$ is
$F_{\tens{S}}(\lambda)\eqdef\langle\tens{S},\lambda^{\otimes3}\rangle$
for $\lambda\in\set{A}^*$, where the brackets denote the natural bilinear pairing.
Since $\vect{a}^{\otimes3}$ corresponds to $\lambda\mapsto\lambda(\vect{a})^3$,
$s(\tens{S})$ is the \emph{Waring rank} of $F_{\tens{S}}$, the least number
of cubes of linear forms whose sum is $F_{\tens{S}}$
\cite[\S1]{gesmundo2019partially}. For background on tensor decompositions, see
\cite{comon2008symmetric,kolda2009tensor,landsberg2012tensors,comon2014tensors}.

\emph{Comon's conjecture} asks whether $\rk(\tens{S})=s(\tens{S})$ for
every symmetric tensor $\tens{S}$ \cite{comon2004report,comon2008symmetric}. Comon, Golub, Lim, and Mourrain
discussed this equality in 2008
\cite[Sections~4.1 and~5]{comon2008symmetric}.
Several rank conditions imply $\rk(\tens{S})=s(\tens{S})$. Write $r_{\mathrm{flat}}$
for the rank of the \emph{first-mode flattening}.\footnote{The rows of this
matrix are indexed by the first tensor index and the columns by the
remaining indices \cite[\S2.4]{kolda2009tensor}.}
Friedland proved equality when $\rk(\tens{S})\le r_{\mathrm{flat}}+1$
\cite[Theorem~1.1]{friedland2016remarks}, and Zhang, Huang, and Qi proved
it when the CP rank is at most the order of the tensor
\cite[Corollary~4.3]{zhang2016comon}. Further sufficient conditions over $\CC$ appear in
\cite{ballico2011lowrank,ballico2013tensor,seigal2020ranks,ballico2018bounds,casarotti2020comon}.
For real symmetric third-order tensors, equality holds whenever
$\rk(\tens{S})\le r_{\mathrm{flat}}+3$ \cite[Theorem~3.1]{li2026comonrankgap}.
In general, however, the two ranks can differ.
Shitov's proposed counterexample over $\CC$ \cite{shitov2018counterexample}
relied on a lower bound for the symmetric rank. A gap was later found
in the proof of that bound \cite{draisma2024erratum}.
In 2024, Shitov reported a third-order counterexample over
every infinite field of characteristic other than $2$ or $3$
\cite[Theorem~3]{shitovhigher}.
Over $\RR$, Shitov reported a fourth-order counterexample
\cite[Theorem~2.2]{shitov2020comon}, and Wang and Seigal gave a sixth-order
counterexample \cite[Theorems~1.9 and~5.2]{wang2023lower}.
More recently, Lovitz constructed an explicit $27\times27\times27$ counterexample
over both $\RR$ and $\CC$ \cite[Theorem~1.1]{Lovitz26:arxiv}.
For fourth-order real symmetric tensors, the gap between symmetric rank
and CP rank can be arbitrarily large. Indeed, there exists a real Hankel
tensor $\tens{H}\in\Sym^4(\RR^4)$ such that
$s(\tens{H}^{\oplus k})-\rk(\tens{H}^{\oplus k})=k$ for every integer
$k\ge1$ \cite[Theorem~2.4]{li2026RankAdditivity}.\footnote{We also use $\rk$ and $s$
for higher orders and allow real coefficients in symmetric decompositions over $\RR$. Here $\tens{H}^{\oplus k}$ denotes the direct sum of
$k$ copies of $\tens{H}$.}

For a symmetric cubic tensor $\tens{S}$, requiring the first two
factors of each CP summand to coincide defines the \emph{partially symmetric rank}
\cite[Definition~1.1]{gesmundo2019partially}
\[
 p_2(\tens{S})\eqdef\min\left\{k\in\mathbb Z_{\ge0}\ \middle|\
 \tens{S}=\sum_{i=1}^k\vect{a}_i\otimes\vect{a}_i\otimes\vect{b}_i,
 \  \vect{a}_i,\vect{b}_i\in\set{A}\right\}.
\]
The inclusions among the three classes of decompositions imply
\begin{equation}\label{eq:rank-chain}
 \rk(\tens{S})\le p_2(\tens{S})\le s(\tens{S}).
\end{equation}
As a partially symmetric variant of Comon's conjecture, Gesmundo, Oneto, and Ventura studied whether requiring equal factors
within each block of a fixed partition of the modes yields the symmetric
rank for every symmetric tensor \cite[Question~1.2]{gesmundo2019partially}.
For cubics and the partition $(2,1)$, the question is whether
$p_2(\tens{S})=s(\tens{S})$. 
Over both $\RR$ and $\CC$, the partially symmetric rank can be strictly
smaller than the symmetric rank. For example, Lovitz constructed a
$27\times27\times27$ symmetric tensor $\tens{S}$ with
$\rk(\tens{S})=55$ and $s(\tens{S})=56$
\cite[Theorem~1.1]{Lovitz26:arxiv}. We can deduce $p_2(\tens{S})\le55$
by regrouping his explicit decomposition
\cite[Section~4, after (4.2)]{Lovitz26:arxiv}.
Since $\rk(\tens{S})=55$, the first inequality in \eqref{eq:rank-chain} implies
$p_2(\tens{S})=55<56=s(\tens{S})$.
% By \cite[Corollary~2.5]{gesmundo2019partially},
% the first partial derivatives of the associated complex cubic have
% \emph{simultaneous Waring rank} $55$, although the cubic has Waring
% rank $56$.\footnote{The simultaneous Waring rank of a family of quadrics
% is the least number of squares of linear forms whose span contains
% every quadric in the family
% \cite[p.~1455 and Definition~2.3]{gesmundo2019partially}.} As Shitov observed
% in the discussion following Theorem~20 \cite[p.~426]{shitov2024more},
% a positive answer contradicts the assertion that the Waring rank of every
% homogeneous polynomial equals the simultaneous Waring rank of its first derivatives
% \cite[Remark~18]{bernardi2018hitchhiker}.
% The same construction for $m=2,3$ copies gives
% $p_2(\tens{S}^{\oplus m})=55m<56m=s(\tens{S}^{\oplus m})$
% over $\RR$ and $\CC$, by the direct sum ranks in
% \cite[Theorem~1.1]{li2026cubicsums}. 
For a fourth-order real example
with strict inequalities for the partitions $(1,1,2)$ and $(1,3)$,
see \cite[Theorem~2.4]{li2026RankAdditivity}.

\subsection{The generic question}
For an irreducible parameter space, a property holds for a \emph{general}
member if it holds on a nonempty Zariski open subset. For tensors of
order $m$ in $n$ variables, the ambient space is $\Sym^m(\CC^n)$.
When a family is specified, we use its relative Zariski topology and
require the open set to be dense in each irreducible component under
consideration. 
In 2006, Comon et al.\
\cite[Section~4]{comon2006genericity}
discussed whether CP rank and symmetric rank agree
generically, including the case in which the symmetric
rank exceeds the dimension of the underlying vector space.
Casarotti, Massarenti, and Mella
\cite[Section~3]{casarotti2020comon}
later explicitly expressed their belief that Comon's
conjecture holds for a general symmetric tensor.
This leads to the following question.
% Comon et al.\ \cite[Section~4]{comon2006genericity} also asked
% whether Comon's conjecture holds for a general symmetric tensor.
% Casarotti, Massarenti, and Mella \cite[Section~3]{casarotti2020comon}
% later expressed their belief that the answer is affirmative.
% This question can be formulated as follows. 
\begin{equation}\label{ques:generic-comon}
\text{\itshape For all $m\ge3$ and $n\ge1$, is $\rk(\tens{S})=s(\tens{S})$ for a general $\tens{S}\in\Sym^{m}(\CC^n)$?}
\end{equation}
Early work on this question considered tensors of prescribed symmetric
rank. 
For $1\le k\le n$, Comon
et al.\ stated \cite[Theorem~5]{comon2006genericity} and later proved
\cite[Proposition~5.3]{comon2008symmetric} that a general complex
symmetric tensor of symmetric rank $k$ in $n$ variables has CP rank $k$. 
Seigal noted that it remained open whether CP rank and symmetric
rank agree generically \cite[p.~22]{seigal2019structured}.
Dewaele, Breiding, and Vannieuwenhoven discussed a related question
for real tensors in their study of the conditioning of tensor decompositions
\cite[Section~1]{dewaele2023three}. 
Generic equality is known in several specific
cases. For example, Ballico, Bernardi, Chiantini, and Guardo established
it for general forms of degrees six and eight in three variables and
for general quartics in four variables
\cite[Examples~3.12 and~3.13]{ballico2018bounds}. 

The known counterexamples over $\CC$ to Comon's conjecture and its
partially symmetric variant do not answer the generic question
in \eqref{ques:generic-comon}. 
For example, Lovitz's cubic above has symmetric rank $56$, whereas
the Alexander--Hirschowitz theorem \cite{alexander1995polynomial} gives
$\lceil 28\cdot29/6\rceil=136$ for a general cubic in $\Sym^3(\CC^{27})$.
Thus Lovitz's cubic lies in a proper Zariski closed subset, the closure of the
cubics expressible as sums of at most $56$ cubes.
To the best of our knowledge, the generic question
in \eqref{ques:generic-comon} still remains open.

\subsection{Main result}\label{subsec:main_results}
In this paper, we give a positive answer to the partially symmetric variant of the generic question in \eqref{ques:generic-comon} for third-order complex symmetric tensors. 
Let $\set{A}$ be an $n$-dimensional complex vector space
with a fixed basis. 
Let $W_n$ denote the generic
Waring rank, that is, the symmetric rank of a general cubic in $\Sym^3(\CC^n)$.
We mainly prove the following result.

\begin{theorem}[Generic equality of partially symmetric and symmetric ranks]
\label{thm:main}
Let $n\ge1$ be an integer.
Then there is a nonempty Zariski open subset
$\Omega_n^{\mathrm{eq}}\subseteq\Sym^3(\set{A})$ such that
\begin{equation}\label{eq:generic-ranks}
p_2(\tens{S})=s(\tens{S})=W_n
\ \ \text{for every }\tens{S}\in\Omega_n^{\mathrm{eq}}.
\end{equation}
\end{theorem}

We first give an equivalent form of the generic rank equality
in \eqref{eq:generic-ranks}.
The Alexander--Hirschowitz theorem
\cite{alexander1995polynomial,brambilla2008alexander} gives
\begin{equation}\label{eq:waring-rank}
W_n=
\begin{cases}
8, & n=5,\\
\left\lceil (n+1)(n+2)/6\right\rceil, & n\ne5.
\end{cases}
\end{equation}
Let $q_n\eqdef W_n-1$. Define
\begin{equation}\label{eq:short-cubics}
 \set{S}_n^{\mathrm{short}}\eqdef
 \{\tens{S}\in\Sym^3(\CC^n)\mid p_2(\tens{S})\le q_n\}.
\end{equation}
For each $n$, the generic equality in \eqref{eq:generic-ranks} holds
if and only if
\begin{equation}\label{eq:bad-locus}
 \overline{\set{S}_n^{\mathrm{short}}}\subsetneq\Sym^3(\CC^n),
\end{equation}
where the bar denotes Zariski closure. Under \eqref{eq:bad-locus},
the complement of this closure meets a nonempty open set of cubics of
Waring rank $W_n$ because $\Sym^3(\CC^n)$ is irreducible. On their
open intersection, \eqref{eq:short-cubics} and \eqref{eq:rank-chain}
imply $W_n\le p_2(\tens{S})\le s(\tens{S})=W_n$.
Conversely, the closed complement of any nonempty open set satisfying
\eqref{eq:generic-ranks} contains $\set{S}_n^{\mathrm{short}}$ and hence
its closure.

The paper is organized as follows.
\Cref{sec:preliminaries} proves \cref{thm:main} for $n\le8$ by grouping
summands into blocks with symmetric sums. For $n\ge9$, it reduces the
problem to an incidence inequality for systems of quadrics.
\Cref{sec:extension} derives codimension bounds from hyperplane sections.
In \cref{sec:relative}, we use marked points and Gram matrices to obtain
codimension bounds in terms of the span dimension and the quadratic width.
\Cref{sec:curves} uses evaluation matrices to count the parameters needed
to describe the spans of squares of points on curves.
\Cref{sec:absolute} combines these estimates to treat components with
large vector spans. In \cref{sec:closing}, we prove the incidence
inequality and complete the proof of \cref{thm:main}.
\Cref{sec:outlook} discusses the remaining question for CP rank.

\section{Small dimensions and reduction to an incidence inequality}
\label{sec:preliminaries}

\subsection{Generic rank equality in at most eight variables}\label{sec:small}

\begin{proposition}[Rank equality in small dimensions]\label{prop:small-ranks}
Let $1\le n\le8$ and let $\tens{S}\in\Sym^3(\set{A})$ be general.
Then $p_2(\tens{S})=s(\tens{S})=W_n$.
\end{proposition}
\begin{proof}
For $m\ge0$ and a subspace $\set{W}\subseteq\set{A}$, let
$\Sigma_m(\set{W})\eqdef
 \{\sum_{i=1}^m\vect{v}_i^{\otimes3}\mid \vect{v}_1,\ldots,\vect{v}_m\in\set{W}\}.$ 
We first show that for any symmetric tensor $\tens{S}$ and any $m\ge0$,
the following implication holds.
\[
 \tens{S}=\sum_{i=1}^m\vect{a}_i\otimes\vect{a}_i\otimes\vect{b}_i\in\Sym^3(\set{A})
 \ \Longrightarrow\  \tens{S}\in\overline{\Sigma_m(\set{A})}.
\]
With $\mathsf T$ denoting ordinary transpose, set
$\matr{K}_i\eqdef\vect{a}_i\vect{b}_i^{\mathsf T}-\vect{b}_i\vect{a}_i^{\mathsf T}$
and $I_{\rm skew}\eqdef\{i\mid\matr{K}_i\ne0\}$.
For $i\notin I_{\rm skew}$, the vectors $\vect{a}_i,\vect{b}_i$ are
linearly dependent. The corresponding summand is zero or a scalar
multiple of a cube, and over $\CC$ the scalar can be absorbed into
the vector. If $I_{\rm skew}=\varnothing$, the claim follows.
Otherwise, interchanging the last two modes and subtracting gives
\begin{equation}\label{eq:skew-relation}
 \sum_{i\in I_{\rm skew}}\vect{a}_i\otimes\matr{K}_i=0.
\end{equation}
Choose a partition of $I_{\rm skew}$ into the largest possible
number of nonempty blocks $I$ subject to the condition that
\[
 \Span\{\matr{K}_i\mid i\in I_{\rm skew}\}
 =\bigoplus_I\Span\{\matr{K}_i\mid i\in I\}.
\]
Projecting the second factor in \eqref{eq:skew-relation} onto the
summand indexed by $I$ gives
$\sum_{i\in I}\vect{a}_i\otimes\matr{K}_i=0$ for each $I$.
By maximality, the bivectors $\vect{a}_i\wedge\vect{b}_i$ in each block
satisfy the connectivity hypothesis of
\cite[Proposition~6.5]{li2026strassengap}.\footnote{Each block defines a
\emph{connected linear matroid} because it admits no further direct sum
decomposition. The
\emph{support} of a nonzero $\vect{a}\wedge\vect{b}$ is
$\Span\{\vect{a},\vect{b}\}$.}
Let $\set{W}_I\eqdef\Span\{\vect{a}_i\mid i\in I\}$,
$d_{W,I}\eqdef\dim\set{W}_I$, and
$d_{\mathrm{skew},I}\eqdef\dim\Span\{\matr{K}_i\mid i\in I\}$.
The cited support bound gives
\[
 d_{W,I}\le\dim\Span\{\vect{a}_i,\vect{b}_i\mid i\in I\}
 \le d_{\mathrm{skew},I}+1.
\]
Contracting the block relation by $\lambda\in\set{A}^*$ gives
$\sum_{i\in I}\lambda(\vect{a}_i)\matr{K}_i=0$.
As $\lambda$ varies, the coefficient tuples form the row space of
$[\,\vect{a}_i\,]_{i\in I}$. This $d_{W,I}$-dimensional space lies in
the space of relations among the $\matr{K}_i$, which has dimension
$|I|-d_{\mathrm{skew},I}$ by rank--nullity. Combining this inclusion
with the support bound and \eqref{eq:waring-rank}, we obtain
\[
 |I|\ge d_{\mathrm{skew},I}+d_{W,I}\ge 2d_{W,I}-1\ge W_{d_{W,I}}.
\]
Indeed, for $1\le j\le8$, we have
\[
 6(2j-1)-(j+1)(j+2)=(j-1)(8-j)\ge0
 \ \Longrightarrow\ 
 \left\lceil\frac{(j+1)(j+2)}6\right\rceil\le2j-1.
\]
The exceptional value $W_5=8$ also satisfies $W_5\le 2\cdot5-1$.

Each block sum is invariant under interchange of the first two modes
by construction and of the last two by the block relation. Since these
two transpositions generate all permutations of the modes, we have
\[
 \sum_{i\in I}\vect{a}_i\otimes\vect{a}_i\otimes\vect{b}_i
 \in(\set{W}_I^{\otimes2}\otimes\set{A})\cap\Sym^3(\set{A})
 =\Sym^3(\set{W}_I)=\overline{\Sigma_{|I|}(\set{W}_I)}.
\]
The last equality follows from $|I|\ge W_{d_{W,I}}$ by padding with zeros.
The product of the sets $\Sigma_{|I|}(\set{W}_I)$ is dense in the product
of their closures. By continuity of addition, summing the blocks and
the remaining cubes therefore gives $\tens{S}\in\overline{\Sigma_m(\set{A})}$.
Taking $m=q_n$ and padding shorter decompositions with zeros, we obtain
from \eqref{eq:short-cubics} that
$\overline{\set{S}_n^{\mathrm{short}}}
 \subseteq\overline{\Sigma_{q_n}(\set{A})}\subsetneq\Sym^3(\set{A}).$ 
Indeed, we have $s(\tens{S})=W_n>q_n$ on a nonempty open set.
This proves \eqref{eq:bad-locus}, including $n=1$ with $\Sigma_0(\set{A})=\{0\}$.
\end{proof}

The preceding argument uses $2d-1\ge W_d$ for all $1\le d\le n$
to ensure that, for each block $I$, sums of $|I|$ cubes are dense
in $\Sym^3(\set{W}_I)$.
At $n=9$, however, we have $2n-1=17<W_9=19$, so the block size
bound no longer guarantees density for a block spanning $\set{A}$.
For $n\ge9$, we therefore prove
\eqref{eq:bad-locus} by estimating the dimension of the set of
symmetric tensors admitting a partially symmetric decomposition
with fewer than $W_n$ terms.

\subsection{Spans of squares and contractions}\label{subsec:notation}
For $j=2,3$ and integers $m\ge0$, define
\[
 N_j(m)\eqdef\dim\Sym^j(\CC^m)=\binom{m+j-1}{j}.
\]
We take $\binom tj=0$ for integers $0\le t<j$.
For the remainder of this section, assume $n\ge9$. Then
\eqref{eq:waring-rank} gives $6q_n<n(n+3)+2$.
Since both sides are even, we have
\begin{equation}\label{eq:critical-deficit}
 q_n\le n(n+3)/6,\ \  N_3(n)-nq_n\ge n/3.
\end{equation} 
Write $\PP(\set{A})$ for the projective space of one-dimensional subspaces
$[\vect{z}]\eqdef\CC\vect{z}$ of $\set{A}$, with $\vect{z}\ne0$.
We give projective zero sets their reduced
structure, ignoring multiplicities \cite[Tag~01J4]{stacksProject}.
For a nonempty closed set $\set{Y}\subseteq\PP(\set{A})$, its
\emph{vector span} $\set{W}$ is the linear span of its representatives.
Write $d_Y\eqdef\dim\set{Y}$ and $d_W\eqdef\dim\set{W}$. The projective
span of $\set{Y}$ is $\PP(\set{W})$, of dimension $d_W-1$.
Write $\set{R}\eqdef\Sym(\set{A}^*)$ and $\set{R}_j\eqdef\Sym^j(\set{A}^*)$ for $j\ge0$.
For any ambient projective space $\PP(\set{B})$ containing $\set{Y}$, let
$I_{\PP(\set{B})}(\set{Y})_j\subseteq\Sym^j(\set{B}^*)$ denote the degree-$j$
part of its vanishing ideal. We omit the ambient space when it is clear.
For instance, we have
$I_{\PP(\set{A})}(\set{Y})_1=\set{W}^\perp$,
where $\perp$ denotes the annihilator under the natural pairing.

Call the entries of an ordered tuple $Z=([\vect{z}_i])_{i=1}^k$
its \emph{marked points}. Choose nonzero representatives $\vect{z}_i$.
In dual bases, the \emph{evaluation matrix} in degree $j$ is the transpose of
$\matr{V}_j(Z)\eqdef[\,\vect{z}_i^{\otimes j}\,]_{i=1}^k$.
Rescaling the representatives preserves the column span and rank of
$\matr{V}_j(Z)$ and the kernel of its transpose, while
$\ker\matr{V}_j(Z)$ may change.
The \emph{Hilbert function} of $\set{Y}$
\cite[Chapter~I, \S\S2 and~7]{hartshorne1977algebraic} is given by
\begin{equation}\label{eq:hilbert-evaluation}
 h_{\set{Y}}(j)\eqdef\dim(\set{R}_j/I(\set{Y})_j)
 =\dim\Span\{\vect{z}^{\otimes j}\mid[\vect{z}]\in\set{Y}\}.
\end{equation}
The second equality holds because $I(\set{Y})_j$ is the annihilator
of the span on the right.
Taking $j=1$ in \eqref{eq:hilbert-evaluation}, we obtain $h_{\set{Y}}(1)=d_W$.
We call $w_{\set{Y}}\eqdef h_{\set{Y}}(2)$ the \emph{quadratic width}
of $\set{Y}$. For each fixed $j$, if $\set{Y}$ is irreducible and
$Z\in\set{Y}^k$ is general, then we have
\begin{equation}\label{eq:subtuple-rank}
 \rank\matr{V}_j(Z_I)=\min\{|I|,h_{\set{Y}}(j)\}
 \ \text{for every } I\subseteq\{1,\ldots,k\},
\end{equation}
where $Z_I$ is the subtuple indexed by $I$. For each nonempty $I$,
\eqref{eq:hilbert-evaluation} allows us to choose the points indexed by $I$
so that $\min\{|I|,h_{\set{Y}}(j)\}$ columns of $\matr{V}_j(Z_I)$ are
linearly independent. A minor of this order is therefore nonzero on a
nonempty open subset of $\set{Y}^k$. Since there are only finitely many
subsets $I$ and $\set{Y}^k$ is irreducible, all these rank conditions
hold simultaneously on a nonempty open set. The case $I=\varnothing$
is immediate.

For a tuple $Z$ and a subspace $\set{E}\subseteq\Sym^2(\set{A})$,
define the \emph{span of squares} of $Z$ and the \emph{first prolongation}
of $\set{E}$ \cite[Definition~1.1 and Lemma~2.2]{sidman2009prolongations}
by
\begin{equation}\label{eq:prolong}
 \set{E}_Z\eqdef\operatorname{im}\matr{V}_2(Z),\ \ 
 \set{P}(\set{E})\eqdef(\set{E}\otimes\set{A})\cap\Sym^3(\set{A}).
\end{equation}
Likewise, let $\set{E}_{\set{Y}}$ denote the span of all squares from
$\set{Y}$. By \eqref{eq:hilbert-evaluation}, we have
$w_{\set{Y}}=h_{\set{Y}}(2)=\dim\set{E}_{\set{Y}}$.
For $\lambda\in\set{A}^*$, the \emph{last-mode contraction} $c_\lambda$
applies $\lambda$ to the last factor \cite[\S2.5]{kolda2009tensor}.
In particular, for $j\ge1$, we have
$c_\lambda\vect{z}^{\otimes j}=\lambda(\vect{z})\vect{z}^{\otimes(j-1)}$.
By \eqref{eq:prolong}, a cubic belongs to $\set{P}(\set{E})$ precisely
when all its contractions belong to $\set{E}$. The directional
derivative of $F_{\tens{S}}$ in direction $\lambda$ corresponds to
$3c_\lambda\tens{S}$. The \emph{simultaneous Waring rank} of the
first derivatives is the least number of squares of linear forms
whose span contains all these derivatives. Permuting the modes
changes the convention $(1,2)$ in
\cite[Corollary~2.5, equation~(2.6)]{gesmundo2019partially} to
our convention $(2,1)$. The factor $3$ does not affect the span.
Consequently, for every $k\ge1$, we have
\[
 p_2(\tens{S})\le k\ \Longleftrightarrow\ 
 \tens{S}\in\set{P}(\set{E}_Z)\ \text{for some }Z\in\PP(\set{A})^k .
\]

Define the open set
\begin{equation}\label{eq:independent-squares}
 \Omega_{q_n}^{\mathrm{pts}}\eqdef
 \{Z\in\PP(\set{A})^{q_n}\mid\dim\set{E}_Z=q_n\}.
\end{equation}
By polarization, the squares span $\Sym^2(\set{A})$.
From any list of at most $q_n$ squares, select a basis of its span.
Since $q_n<N_2(n)$ by \eqref{eq:waring-rank}, we can extend this basis
to $q_n$ independent squares. By \eqref{eq:prolong}, the resulting
prolongation contains the original one. Conversely, for every tuple in
\eqref{eq:independent-squares}, the preceding equivalence bounds the
partially symmetric rank of each cubic in the prolongation by $q_n$.
Thus \eqref{eq:short-cubics} gives
\begin{equation}\label{eq:short-union}
 \set{S}_n^{\mathrm{short}}=\bigcup_{Z\in\Omega_{q_n}^{\mathrm{pts}}}\set{P}(\set{E}_Z).
\end{equation}

\subsection{Systems of quadrics satisfying the Euler relation}\label{sec:fixed}
In coordinates $X_1,\ldots,X_n$ on $\set{A}$, we call a tuple of
quadrics an \emph{Euler system} if it belongs to the space
\begin{equation}\label{eq:euler-systems}
 \operatorname{Sys}(\set{A})\eqdef
 \left\{(Q_i)_{i=1}^n\in\set{R}_2^n\;\middle|\;\sum_i X_iQ_i=0\right\}.
\end{equation}
For $\vect{\omega}=(Q_i)$, let $\vect{\omega}(\vect{z})\eqdef\sum_iQ_i(\vect{z})X_i$
and $\operatorname{Zeros}(\vect{\omega})\eqdef
\{[\vect{z}]\in\PP(\set{A})\mid\vect{\omega}(\vect{z})=0\}$.
For a subspace $\set{E}\subseteq\Sym^2(\set{A})$, define its annihilator by
$\set{E}^\perp\eqdef\{Q\in\set{R}_2\mid\langle Q,\matr{A}\rangle=0
 \text{ for all }\matr{A}\in\set{E}\}.$ 
The multiplication map $\mu_{\set{E}}\colon(\set{E}^\perp)^n\to\set{R}_3$,
$(Q_i)\mapsto\sum_i X_iQ_i$, satisfies
$\ker\mu_{\set{E}}=\operatorname{Sys}(\set{A})\cap(\set{E}^\perp)^n$ and 
$\operatorname{im}\mu_{\set{E}}=\set{R}_1\set{E}^\perp.$ 
The identity $\langle X_iQ,\tens{S}\rangle=\langle Q,c_{X_i}\tens{S}\rangle$
holds on cubes and extends by linearity to all cubics, since cubes span
$\Sym^3(\set{A})$. It therefore follows from \eqref{eq:prolong} that
\begin{equation}\label{eq:multiplication-duality}
 (\set{R}_1\set{E}^\perp)^\perp=\set{P}(\set{E}).
\end{equation}
For $\set{E}=0$, the map $\mu_0$ is onto since every cubic monomial
has a coordinate factor. By \eqref{eq:multiplication-duality}, we obtain
$\rank\mu_0-\rank\mu_{\set{E}}=\dim\set{P}(\set{E})$.
The domains of $\mu_0$ and $\mu_{\set{E}}$ differ in dimension by
$n\dim\set{E}$. Subtracting the rank difference and using
$\ker\mu_0=\operatorname{Sys}(\set{A})$, we obtain
\begin{equation}\label{eq:system-conditions}
 \codim_{\operatorname{Sys}(\set{A})}(\ker\mu_{\set{E}})
 =n\dim\set{E}-\dim\set{P}(\set{E}).
\end{equation}

\subsection{Generic points and the incidence inequality}\label{subsec:families}
We make all subsequent parameter counts in an algebraically closed
extension $\mathbb F/\CC$ of infinite transcendence degree, extending
vector spaces and equations by scalars. In particular, $[\vect{z}]$
now denotes the line $\mathbb F\vect{z}$. Let $K\supseteq\CC$ be any
algebraically closed subfield of finite transcendence degree over $\CC$.
For a tuple $x$ of coefficients, points or linear subspaces, use
affine or Grassmannian charts to define
$\tau_K(x)\eqdef\operatorname{trdeg}_K K(x)$.
An overline on a field denotes its algebraic closure in $\mathbb F$.
The dimension formula \cite[Tag~0B1C]{stacksProject} identifies
$\tau_K(x)$ with the dimension of the smallest closed set over $K$
containing $x$. A point of an irreducible $K$-variety is
\emph{generic over $K$} if it lies on no proper closed $K$-subvariety.
Additivity of transcendence degree in towers gives
\begin{equation}\label{eq:tower}
 \tau_K(x,y)=\tau_K(x)+\tau_{\overline{K(x)}}(y).
\end{equation}
Thus a choice on a variety defined over $K$ contributes at most its
dimension, with equality for a generic point of a largest component.
Such a choice amounts to embedding the function field into
$\mathbb F$ over $K$, possible by the assumption on transcendence
degree. Enlarging the ground field cannot increase $\tau_K(x)$.
Components of a closed set defined over $K(x)$
are defined over $\overline{K(x)}$, since integrality over an
algebraically closed field is geometric
\cite[Tags~020I, 020J and~038K]{stacksProject}.
Consequently, recording a component, its span and its space of
quadrics adds no transcendence degree. The infinitude of $K$ makes $K^r$ Zariski dense in $\mathbb F^r$.
Thus the general linear forms in \cref{sec:extension} can be chosen
over $K$ even for varieties defined over $\mathbb F$.

For a system $\vect{\omega}$ in \eqref{eq:euler-systems}, define
$\mathsf{cd}_K(\vect{\omega})\eqdef\dim\operatorname{Sys}(\set{A})-\tau_K(\vect{\omega})$.
Write $\operatorname{Fib}(\set{U})$ for the affine space of systems
with the same full restriction as $\vect{\omega}$ to $\set{U}$,
meaning equality of all covector values there.
When both the subspace and prescribed values are defined over $K$,
set $\mathsf{cd}_{K,\set{U}}(\vect{\omega})\eqdef
\dim\operatorname{Fib}(\set{U})-\tau_K(\vect{\omega})$.
These ambient spaces and their restrictions are always taken in
coordinates defined over the ground field.

For $n\ge9$, it suffices to show that every $Z\in\Omega_{q_n}^{\mathrm{pts}}$
and every system $\vect{\omega}$ vanishing on $Z$ satisfy the
\emph{incidence inequality}
\begin{equation}\label{eq:critical-incidence}
 \tau_\CC(\vect{\omega},Z)<\dim\operatorname{Sys}(\set{A})+n/3.
\end{equation}
Indeed, suppose that \eqref{eq:bad-locus} fails. Restrict the map
summing $q_n$ partially symmetric terms to the inverse image of
$\Sym^3(\set{A})$. By \eqref{eq:short-cubics}, the image of the
restriction is dense in $\Sym^3(\set{A})$. Since the target is
irreducible and the source has finitely many irreducible components,
one component maps dominantly to the target. Its generic point over
$\CC$ gives a cubic $\tens{S}$ with $\tau_\CC(\tens{S})=N_3(n)$.
The basis extension argument for \eqref{eq:short-union} also applies
over $\mathbb F$, so we may choose $Z\in\Omega_{q_n}^{\mathrm{pts}}$
with $\tens{S}\in\set{P}(\set{E}_Z)$. Over $\overline{\CC(Z)}$, the cubic
$\tens{S}$ contributes at most $\dim\set{P}(\set{E}_Z)$ parameters.
A system $\vect{\omega}$ chosen generically in $\ker\mu_{\set{E}_Z}$
over the same field vanishes on $Z$ and contributes exactly
$\dim\ker\mu_{\set{E}_Z}$ parameters. Applying \eqref{eq:tower}
separately to $(Z,\tens{S})$ and $(Z,\vect{\omega})$ and using
\eqref{eq:system-conditions} and \eqref{eq:critical-deficit}, we obtain
\[
 \begin{aligned}
 \tau_\CC(\vect{\omega},Z)-\dim\operatorname{Sys}(\set{A})
 =\tau_\CC(Z)+\dim\set{P}(\set{E}_Z)-nq_n
 \ge N_3(n)-nq_n\ge n/3,
 \end{aligned}
\]
contrary to \eqref{eq:critical-incidence}.

\section{Hyperplane sections and codimension estimates}\label{sec:extension}

\subsection{Hyperplane sections and contraction ranks}\label{subsec:component-families}
Let $\set{X}$ be an integral projective variety of positive dimension.
A general hyperplane cuts out an effective Cartier divisor on $\set{X}$.
If $\dim\set{X}\ge2$, this divisor is reduced and irreducible by
Bertini's theorem \cite[Theorem~6.10]{jouanolou1983bertini}
(see also \cite[Tag~0G4F]{stacksProject} for irreducibility).
If $\dim\set{X}=1$, a general hyperplane avoids the finite singular
locus and meets the smooth locus transversely
\cite[Tag~0FD6]{stacksProject}. In particular, the final
section by $\dim\set{X}$ general hyperplanes consists of $\deg\set{X}$
distinct points. For $k=1,2$ and general linear forms $\lambda_j$, we have
\begin{equation}\label{eq:section-ideal}
 I\left(\bigcup_{j=1}^k\bigl(\set{X}\cap\PP(\ker\lambda_j)\bigr)\right)_k
 = I(\set{X})_k+\mathbb F\,\lambda_1\cdots\lambda_k .
\end{equation}
To prove \eqref{eq:section-ideal}, consider a section of
$\mathcal O_{\set{X}}(k)$ vanishing on all $k$ divisors.
By the Cartier divisor sequence in degree $k$
\cite[Tag~0C6K]{stacksProject}, this section is $\lambda_1$ times a
section of $\mathcal O_{\set{X}}(k-1)$. When $k=2$, the quotient vanishes on the second divisor
away from the first. Since the two divisors have no common component
and the second is reduced, the quotient vanishes on the entire second
divisor and is divisible by $\lambda_2$. In either case, division by
$\lambda_1\cdots\lambda_k$ leaves a global regular function, hence a constant
\cite[Tag~04L2(4)]{stacksProject}.

\begin{lemma}[Spans and contraction ranks of successive sections]\label{lem:cuts}
Let $\set{Y}\subseteq\PP(\set{A})$ be integral of dimension $d_Y\ge1$
with vector span $\set{W}$ of dimension $d_W$, and let
$\set{E}_{\set{Y}}\subseteq\set{E}\subseteq\Sym^2(\set{W})$.
For general $\lambda_1,\ldots,\lambda_{d_Y+1}\in\set{W}^*$, define
\[
 \set{W}^{\mathrm{sec}}_i\eqdef\set{W}\cap\bigcap_{j=1}^i\ker\lambda_j,\ \ 
 \set{K}_i\eqdef\set{E}\cap\Sym^2(\set{W}^{\mathrm{sec}}_i),\ \ 
 \set{Y}_i\eqdef\set{Y}\cap\PP(\set{W}^{\mathrm{sec}}_i).
\]
For $i=0$, we have $\set{W}^{\mathrm{sec}}_0=\set{W}$, $\set{K}_0=\set{E}$ and
$\set{Y}_0=\set{Y}$. Then the following statements hold.
\begin{enumerate}[nosep]
\item\label{item:cut-sections}
For $0\le i\le d_Y$, the section $\set{Y}_i$ spans $\PP(\set{W}^{\mathrm{sec}}_i)$.
It is integral for $i<d_Y$ and finite and reduced for $i=d_Y$.
\item\label{item:cut-products}
For $1\le i\le d_Y+1$, contraction by $\lambda_i$ maps
$\set{K}_{i-1}$ onto $\set{W}^{\mathrm{sec}}_{i-1}$ with kernel $\set{K}_i$.
\end{enumerate}
\end{lemma}
\begin{proof}
At each step, Bertini's theorem gives the asserted integrality or
reducedness. To prove \ref{item:cut-sections}, assume inductively
that $\set{Y}_{i-1}$ spans $\PP(\set{W}^{\mathrm{sec}}_{i-1})$. By
\eqref{eq:section-ideal} with $k=1$ on $\set{Y}_{i-1}$, any linear
form vanishing on $\set{Y}_i$ restricts to a multiple of $\lambda_i$
on $\set{W}^{\mathrm{sec}}_{i-1}$. Taking annihilators gives the asserted span.

For \ref{item:cut-products}, contraction selects the first column
in coordinates starting with $\lambda_i|_{\set{W}^{\mathrm{sec}}_{i-1}}$, giving
the stated kernel. The image contains $\lambda_i(\vect{z})\vect{z}$
for every $[\vect{z}]\in\set{Y}_{i-1}$. For $i\le d_Y$, the points
where $\lambda_i$ is nonzero form a dense open subset of
$\set{Y}_{i-1}$. For $i=d_Y+1$, the form is nonzero at every point
of the finite section. In both cases, \ref{item:cut-sections} shows
that these vectors span $\set{W}^{\mathrm{sec}}_{i-1}$.
\end{proof}
Summing these ranks for $\set{E}=\set{E}_{\set{Y}}$ gives
\begin{equation}\label{eq:cut-width-lower}
 w_{\set{Y}}\ge\sum_{i=1}^{d_Y+1}(d_W-i+1)
 =(d_Y+1)(d_W-d_Y/2).
\end{equation}

\subsection{Quadratic widths under hyperplane restriction}\label{subsec:cubic-growth}
Let $\set{Y}$ be as in \cref{lem:cuts}. Consider a subspace of
$\set{R}_2/I(\set{Y})_2$ of dimension $w_{\rm res}$, and let
$w'_{\rm res}$ denote its restriction rank on a general hyperplane
section. A lower bound on the rank is witnessed by a nonzero minor
on a tuple of section points, so it defines a constructible condition
by Chevalley's theorem \cite[Tag~054K]{stacksProject}. Since the space
of hyperplanes is irreducible and the rank takes finitely many values,
it is constant on a dense open subset.

Choose the forms in \cref{lem:cuts} so that each single section has
restriction rank $w'_{\rm res}$ and \eqref{eq:section-ideal} holds for
each pair of cuts used below. These finitely many open conditions
hold simultaneously for general forms.
For $1\le i\le d_Y+1$, let $\set{Q}_i$ denote the kernel of restriction
to the single section $\set{Y}\cap\PP(\ker\lambda_i)$.
Now restrict $\set{Q}_i$ successively to $\set{Y}_1,\ldots,\set{Y}_{i-1}$.
At step $j<i$, each element of the new kernel vanishes on both sections
of $\set{Y}_{j-1}$ cut out by $\lambda_i$ and $\lambda_j$.
By \eqref{eq:section-ideal} with $k=2$, this kernel has dimension
at most one. Hence $\dim(\set{Q}_i|_{\set{Y}_{i-1}})
\ge w_{\rm res}-w'_{\rm res}-(i-1)$.
Since $\sum_{j<i}\set{Q}_j$ vanishes on $\set{Y}_{i-1}$,
adding $\set{Q}_i$ increases the dimension by at least
$\dim(\set{Q}_i|_{\set{Y}_{i-1}})$. Summing over $i$, we obtain
\[
 w_{\rm res}\ge\dim\sum_{i=1}^{d_Y+1}\set{Q}_i
 \ge\sum_{i=1}^{d_Y+1}\dim\bigl(\set{Q}_i|_{\set{Y}_{i-1}}\bigr)
 \ge (d_Y+1)(w_{\rm res}-w'_{\rm res})-\binom{d_Y+1}{2}.
\]
Comparing the first and last terms and solving for $w'_{\rm res}$, we obtain
\begin{equation}\label{eq:subspace-width-cut}
 w'_{\rm res}\ge\frac{d_Y}{d_Y+1}w_{\rm res}-\frac{d_Y}{2}.
\end{equation}

\subsection{Restrictions of Euler systems and codimension}\label{subsec:restrictions}
The \emph{full restriction} $\operatorname{res}_{\set{H}}(\vect{\omega})$
to $\set{H}\subseteq\set{A}$ retains values in $\set{A}^*$.
Composing with $\set{A}^*\to\set{H}^*$ gives the \emph{internal
restriction} in $\operatorname{Sys}(\set{H})$. Since squares span
$\Sym^2(\set{H})$, the translation space of $\operatorname{Fib}(\set{H})$
is $\ker\operatorname{res}_{\set{H}}=\ker\mu_{\Sym^2(\set{H})}$.

\begin{proposition}[Codimension under hyperplane restriction]\label{lem:curve-jets}
Let $\vect{\omega}\in\operatorname{Fib}(\set{U})$ with $\set{U}$ and
the prescribed full restriction defined over $K$. Let $\set{Y}$
be a component of $\operatorname{Zeros}(\vect{\omega})$ as in
\cref{lem:cuts}, with $\set{W}\not\subseteq\set{U}$.
Choose general forms $\lambda_1,\ldots,\lambda_{d_Y}\in\set{A}^*$ over $K$
and define the flag by $\set{H}_0\eqdef\set{A}$ and
$\set{H}_i\eqdef\bigcap_{j=1}^i\ker\lambda_j$ for $1\le i\le d_Y$.
For $0\le i\le d_Y$,
let $\vect{\omega}_i$ denote the internal restriction to $\set{H}_i$.
Set $\set{Y}_i\eqdef\set{Y}\cap\PP(\set{H}_i)$ and define the
\emph{relative quadratic width} by
\begin{equation}\label{eq:flag-widths}
 w_i^{\rm rel}\eqdef\dim\set{E}_{\set{Y}_i}
 -\dim\bigl(\set{E}_{\set{Y}_i}\cap\Sym^2(\set{U}\cap\set{H}_i)\bigr).
\end{equation}
For $i<d_Y$, the section $\set{Y}_i$ is a component of
$\operatorname{Zeros}(\vect{\omega}_i)$. Moreover, we have
\begin{equation}\label{eq:relative-section-steps}
 \mathsf{cd}_{K,\set{U}}(\vect{\omega})
 \ge\sum_{i=1}^{d_Y}w_i^{\rm rel}
 \ge\sum_{i=1}^{d_Y}(d_W-i)=d_Y\left(d_W-\frac{d_Y+1}{2}\right).
\end{equation}
For $\set{U}=0$, we also have
\begin{equation}\label{eq:section-cost}
 \mathsf{cd}_K(\vect{\omega})\ge\mathsf{cd}_K(\vect{\omega}_1)
 +w_{\set{Y}_1}+\sum_{i=1}^{d_Y}(d_W-i).
\end{equation}
\end{proposition}
\begin{proof}
Let $\vect{\eta}$ be an Euler system on $\set{B}$. Under internal
restriction to $\ker\beta$, any additional zero $[\vect{x}]$ satisfies
$\vect{\eta}(\vect{x})\ne0$ and $\vect{\eta}(\vect{x})|_{\ker\beta}=0$.
Thus every additional zero lies in the fiber over $[\beta]$ of the map
\[
 \PP(\set{B})\setminus\operatorname{Zeros}(\vect{\eta})
 \longrightarrow\PP(\set{B}^*),\ \ 
 [\vect{x}]\longmapsto[\vect{\eta}(\vect{x})].
\]
For $\vect{\eta}=0$, the source is empty. Otherwise, the source and
target have the same dimension, so for general $\beta$ the fiber is
finite if the map is dominant and empty otherwise, by the fiber
dimension theorem \cite[Tags~0B2L and~05F7]{stacksProject}.
Each other component meets the chosen component in a proper closed
subset. A general hyperplane cuts this subset in dimension strictly
less than that of the chosen section and avoids it altogether when
the chosen component is a curve.
Since the additional zeros form a finite set, \cref{lem:cuts} now gives
the component assertion by induction, and each point of
$\set{Y}_{d_Y}$ is isolated in the final zero set. In particular,
each $\set{Y}_i$ is a component or a finite union of components and
is therefore defined over $\overline{K(\vect{\omega}_i)}$
by \cref{subsec:families}.

Let $\set{I}_i$ denote the image of $\operatorname{Fib}(\set{U})$
under internal restriction to $\set{H}_i$. In the fiber of
$\set{I}_{i-1}\to\set{I}_i$ over $\vect{\omega}_i$, vanishing on
$\set{Y}_i$ imposes at least $w_i^{\rm rel}$ conditions over
$\overline{K(\vect{\omega}_i)}$.
Indeed, on $\set{H}_i$ the difference of two such lifts takes values in
$\ker(\set{H}_{i-1}^*\to\set{H}_i^*)=
\Span\{\lambda_i|_{\set{H}_{i-1}}\}$.
The translation space of the fiber contains the internal restrictions
to $\set{H}_{i-1}$ of the systems
\[
 \vect{x}\longmapsto
 \nu(\vect{x})\bigl(\mu(\vect{x})\lambda_i-\lambda_i(\vect{x})\mu\bigr),
 \ \ \nu\in\set{U}^\perp,\ \mu\in\set{A}^* .
\]
On $\set{Y}_i$, we have $\lambda_i(\vect{x})=0$, so the coefficient
of $\lambda_i|_{\set{H}_{i-1}}$ is $\nu(\vect{x})\mu(\vect{x})$.
These products span all quadrics on $\set{H}_i$ vanishing on
$\set{U}\cap\set{H}_i$, since any linear form on $\set{H}_i$
annihilating this intersection extends
by zero on $\set{U}$. By duality, their evaluation rank on
$\set{Y}_i$ is $w_i^{\rm rel}$ as defined in \eqref{eq:flag-widths}.
Since $\vect{\omega}_i$ is determined by $\vect{\omega}_{i-1}$ over $K$,
the tower formula \eqref{eq:tower} gives
\[
 \tau_K(\vect{\omega}_{i-1})-\tau_K(\vect{\omega}_i)
 \le\dim\set{I}_{i-1}-\dim\set{I}_i-w_i^{\rm rel}.
\]
Summing over $i$ and using $\tau_K(\vect{\omega}_{d_Y})\le\dim\set{I}_{d_Y}$
gives the first inequality in \eqref{eq:relative-section-steps}.
Since $\set{W}\not\subseteq\set{U}$, the intersection
$\set{Y}\cap\PP(\set{U})$ has dimension less than $d_Y$ if nonempty.
Thus the final section $\set{Y}_{d_Y}$ avoids $\PP(\set{U})$.
Choose a single $\nu\in\set{U}^{\perp}$ nonzero at every point of
$\set{Y}_{d_Y}$. It is then nonzero on a dense open subset of each
earlier section. Varying $\mu$ in the products $\nu\mu$ therefore
gives evaluation rank $d_W-i$ on $\set{Y}_i$ by \cref{lem:cuts}.
This proves the second inequality in \eqref{eq:relative-section-steps}.

For $\set{U}=0$, denote the full restriction
$\operatorname{res}_{\set{H}_1}(\vect{\omega})$ by
$\vect{\omega}_1^{\mathrm{full}}$ and set
$K'\eqdef\overline{K(\vect{\omega}_1^{\mathrm{full}})}$.
The map from $\operatorname{im}\operatorname{res}_{\set{H}_1}$
to $\operatorname{Sys}(\set{H}_1)$ is onto by pullback along a
projection onto $\set{H}_1$. By the preceding argument with
$\set{U}=0$, the full restrictions in the fiber over $\vect{\omega}_1$
differ by $\lambda_1$ times an arbitrary quadric on $\set{H}_1$.
Thus the fiber has dimension $N_2(n-1)$, and vanishing on $\set{Y}_1$
imposes $w_{\set{Y}_1}$ independent conditions over
$\overline{K(\vect{\omega}_1)}$. Since $\vect{\omega}_1^{\mathrm{full}}$
determines $\vect{\omega}_1$ over $K$, \eqref{eq:tower} gives
\[
 \tau_K(\vect{\omega}_1^{\mathrm{full}})-\tau_K(\vect{\omega}_1)
 \le N_2(n-1)-w_{\set{Y}_1}.
\]
After fixing $\vect{\omega}_1^{\mathrm{full}}$, we work over $K'$ with $\set{U}=\set{H}_1$.
The original flag lies in $\set{H}_1$ from the first cut onward,
so we choose a new general flag over $K'$ whose final section of
$\set{Y}$ avoids $\PP(\set{H}_1)$. As
$\set{W}\not\subseteq\set{H}_1$, we may apply
\eqref{eq:relative-section-steps} to $\operatorname{Fib}(\set{H}_1)$ to obtain
$\mathsf{cd}_{K',\set{H}_1}(\vect{\omega})\ge\sum_{i=1}^{d_Y}(d_W-i)$.
By \eqref{eq:tower}, we have
$\tau_K(\vect{\omega})=\tau_K(\vect{\omega}_1^{\mathrm{full}})+\tau_{K'}(\vect{\omega})$.
Rank--nullity for $\operatorname{res}_{\set{H}_1}$ therefore gives
\[
 \mathsf{cd}_K(\vect{\omega})
 =\mathsf{cd}_K(\vect{\omega}_1)
 +\bigl[N_2(n-1)-\bigl(\tau_K(\vect{\omega}_1^{\mathrm{full}})-\tau_K(\vect{\omega}_1)\bigr)\bigr]
 +\mathsf{cd}_{K',\set{H}_1}(\vect{\omega}).
\]
The middle term is at least $w_{\set{Y}_1}$, so the bound on the last term gives
\eqref{eq:section-cost}.
\end{proof}

\section{Codimension bounds from marked points}\label{sec:relative}

We count the parameters of a component's vector span using the
Grassmannian of $d$-dimensional subspaces of $\set{A}$
\cite[Tag~089R]{stacksProject}. In a standard chart, each subspace
is the graph of a linear map $\mathbb F^d\to\mathbb F^{n-d}$.
Counting the free entries of its matrix gives
\begin{equation}\label{eq:span-parameters}
 \dim\operatorname{Gr}(d,\set{A})=d(n-d).
\end{equation}

\subsection{First prolongations and contraction ranks}\label{subsec:prolongation}
Let $\set{E}\subseteq\Sym^2(\set{W})$ be a subspace of dimension $d_E$, where
$\set{W}\subseteq\set{A}$. Symmetry in \eqref{eq:prolong} gives
$\set{P}(\set{E})\subseteq\Sym^3(\set{W})$.
Let $\langle\set{E}^\perp\rangle$ denote the ideal of $\set{R}$ generated by
$\set{E}^\perp\subseteq\set{R}_2$. By \eqref{eq:multiplication-duality}, the Hilbert
function $h$ of $\set{R}/\langle\set{E}^\perp\rangle$ satisfies
$h(2)=d_E$ and $h(3)=\dim\set{P}(\set{E})$.
For $t\in\RR$ and integers $j\ge1$, we use the polynomial extension
$\binom tj\eqdef t(t-1)\cdots(t-j+1)/j!$.
Since the quotient is generated in degree one, Eliahou's form
\cite[Theorem~5.10]{eliahou2018wilf} of Macaulay's growth theorem
\cite{macaulay1927enumeration} gives
$h(3)\le\binom{x+1}{3}$ for $\binom{x}{2}=h(2)$ and $x\ge1$.
Solving $\binom{x}{2}=d_E$ for $x\ge1$ and substituting in the bound
for $h(3)$, we obtain the following estimate, with $M$ defined on $[0,\infty)$.
\begin{equation}\label{eq:m-envelope}
 \dim\set{P}(\set{E})\le M(d_E),\ \ 
 M(m)\eqdef\frac{m(3+\sqrt{1+8m})}{6}
 \le\frac{\sqrt2}{3}m^{3/2}+\frac m2+\frac{\sqrt m}{24\sqrt2}.
\end{equation}
The last inequality follows by rationalizing
$\sqrt{1+8m}-\sqrt{8m}$ for $m>0$, with equality at zero.
In particular, \eqref{eq:m-envelope} gives $M(N_2(j))=N_3(j)$.

\begin{lemma}[Prolongation dimension from successive contractions]\label{lem:flag-prolong}
Let $\set{E}\subseteq\Sym^2(\set{W})$, with $\dim\set{W}=d_W$ and $\dim\set{E}=d_E$.
Fix $1\le\ell\le d_W$.
For $\lambda_1,\ldots,\lambda_\ell\in\set{W}^*$, set
$\set{K}_0\eqdef\set{E}$ and $\set{K}_i\eqdef\ker(c_{\lambda_i}|_{\set{K}_{i-1}})$.
If $\rank(c_{\lambda_i}|_{\set{K}_{i-1}})=d_W-i+1$ for $1\le i\le\ell$,
then we have
\begin{equation}\label{eq:iterated-contractions}
 \dim\set{P}(\set{E})\le d_{\mathrm{prol}}^{\mathrm{ub}}(d_E,d_W,\ell)\eqdef
 \ell d_E-d_W\binom{\ell}{2}+\binom{\ell}{3}
 +M\left(d_E-\ell d_W+\binom{\ell}{2}\right).
\end{equation}
\end{lemma}
\begin{proof}
A quadratic tensor is determined by its first contractions.
For $\tens{S}\in\set{P}(\set{K}_{i-1})$, we can therefore use
commutativity of contractions to obtain
\[
 \begin{aligned}
 c_{\lambda_i}\tens{S}=0
 \ \Longleftrightarrow\
 c_{\lambda_i}c_\alpha\tens{S}=0
      \ \text{for all }\alpha\in\set{W}^*
 \ \Longleftrightarrow\
 c_\alpha\tens{S}\in\set{K}_i
      \ \text{for all }\alpha\in\set{W}^*
 \ \Longleftrightarrow\
 \tens{S}\in\set{P}(\set{K}_i).
 \end{aligned}
\]
Thus the kernel of contraction by $\lambda_i$ on $\set{P}(\set{K}_{i-1})$
is $\set{P}(\set{K}_i)$. Since the image lies in $\set{K}_{i-1}$,
iterating rank--nullity and applying \eqref{eq:m-envelope} to the
final kernel gives
\[
 \dim\set{P}(\set{E})\le\sum_{i=0}^{\ell-1}\dim\set{K}_i+M(\dim\set{K}_\ell).
\]
Substituting $\dim\set{K}_i=d_E-id_W+\binom i2$ and summing gives
\eqref{eq:iterated-contractions}.
\end{proof}

\subsection{Codimension bounds in terms of the span dimension}\label{subsec:single-count}
Fix a $K$-defined restriction fiber $\operatorname{Fib}(\set{U})$,
with $\dim\set{U}=d_U$. Let $\vect{\omega}$ belong to this fiber,
and let $\set{W}\subseteq\set{A}$ have dimension $d_W$.
Set $\set{J}\eqdef\set{U}\cap\set{W}$ and $d_J\eqdef\dim\set{J}$.
For a tuple $Z\in\PP(\set{W})^m$ of zeros of $\vect{\omega}$, suppose
that $d_Y$ and $\gamma$ satisfy
\[
 \tau_{\overline{K(\vect{\omega},\set{W})}}(Z)\ge md_Y,\ \ 
 \tau_{\overline{K(\set{W})}}(Z)\le m(d_W-1)-\gamma .
\]
Set $\set{E}\eqdef\Sym^2(\set{J})+\set{E}_Z$ and
$w_{\mathrm{rel}}\eqdef\dim\set{E}-N_2(d_J)$, the dimension contributed
by the marked squares modulo $\Sym^2(\set{J})$.
Let $D\ge\dim\set{P}(\set{E})$. We bound
$\tau_K(\vect{\omega},\set{W},Z)$ from below by first fixing
$(\vect{\omega},\set{W})$ and from above by first fixing $(\set{W},Z)$.
Comparing these bounds gives
\begin{equation}\label{eq:tuple-balance}
\begin{aligned}
 \dim\operatorname{Fib}(\set{U})-\tau_K(\vect{\omega},\set{W})
 &\ge nw_{\mathrm{rel}}-D+N_3(d_J)+\gamma-m(d_W-1-d_Y)\\
 &\ -d_J(d_U-d_J)-(d_W-d_J)(n-d_W).
\end{aligned}
\end{equation}
To count the additional conditions imposed by $Z$, set
$\set{E}'\eqdef\Sym^2(\set{U})+\set{E}$. The two summands intersect
in $\Sym^2(\set{J})$. For their prolongations, we have
\[
 \set{P}(\set{E}')=\Sym^3(\set{U})+\set{P}(\set{E}),\ \ 
 \Sym^3(\set{U})\cap\set{P}(\set{E})=\Sym^3(\set{J}).
\]
Indeed, extend a common basis of $\set{J}$ to bases of $\set{U}$ and
$\set{W}$. By symmetry, a cubic in $\set{P}(\set{E}')$ has no nonzero
entry involving both a complementary direction in $\set{U}$ and one
in $\set{W}$. Subtract the part supported on $\set{U}$, including
all entries supported on $\set{J}$. The remainder is supported on
$\set{W}$ and its contractions lie in
$\set{E}'\cap\Sym^2(\set{W})=\set{E}$.

Evaluation at $Z$ on $\ker\operatorname{res}_{\set{U}}$ has kernel
$\ker\mu_{\set{E}'}$. Subtracting the codimensions in
\eqref{eq:system-conditions} for $\set{E}'$ and $\Sym^2(\set{U})$,
we find that this evaluation has rank
\[
 n w_{\mathrm{rel}}-\dim\set{P}(\set{E})+N_3(d_J)
 \ge n w_{\mathrm{rel}}-D+N_3(d_J).
\]
Over $\overline{K(\set{W},Z)}$, these affine conditions on
$\vect{\omega}$ and the tower formula \eqref{eq:tower} give
\[
 \begin{aligned}
 \tau_K(\vect{\omega},\set{W})+md_Y
 &\le\tau_K(\vect{\omega},\set{W},Z)\\
 &\le\tau_K(\set{W})+m(d_W-1)-\gamma
 \ +\dim\operatorname{Fib}(\set{U})-n w_{\mathrm{rel}}+D-N_3(d_J).
 \end{aligned}
\]
Choosing $\set{J}\subseteq\set{U}$ and then
$\set{W}/\set{J}\subseteq\set{A}/\set{J}$ requires at most
$d_J(d_U-d_J)+(d_W-d_J)(n-d_W)$ parameters by
\eqref{eq:span-parameters}, proving \eqref{eq:tuple-balance}.

To state the bound that depends only on the dimension of the subvariety, define
\begin{equation}\label{eq:component-dimension-cost}
 A_n(x)\eqdef n\binom{x+1}{2}-\binom{x+1}{3}.
\end{equation}
We retain the span as a parameter because fixing the full restriction
there preserves vanishing on a subvariety even if it ceases to be a component.

\begin{proposition}[Codimension imposed by a spanning subvariety]\label{lem:component}
With $\vect{\omega},\set{U},\set{W},\set{J}$ as above, assume
$d_J<d_W$ and that an integral subvariety
$\set{Y}\subseteq\operatorname{Zeros}(\vect{\omega})$ of dimension
$d_Y\ge1$ has vector span $\set{W}$. Then the following bounds hold.
\begin{enumerate}[nosep]
\item\label{item:component-absolute}
If $\set{U}=0$, then we have
\begin{equation}\label{eq:cost}
 \mathsf{cd}_K(\vect{\omega})\ge
 A_n(d_Y)+d_Y(n-d_W)(d_W-d_Y-1)\ge A_n(d_Y).
\end{equation}
\item\label{item:component-relative}
If $d_U,d_W\le n/2$, then we have
\begin{equation}\label{eq:half-price}
 \dim\operatorname{Fib}(\set{U})-\tau_K(\vect{\omega},\set{W})
 \ge (d_W-d_J)\, d_Y\left(\frac n2-\frac{d_Y-1}{6}\right).
\end{equation}
\end{enumerate}
\end{proposition}
\begin{proof}
Set $d_{\mathrm{rem}}\eqdef\max\{d_J-d_Y,0\}$ and choose general
linear forms $\lambda_1,\ldots,\lambda_{d_Y}$ on $\set{W}$.
Since $\set{J}$ is a proper subspace of the span $\set{W}$,
the intersection $\set{Y}\cap\PP(\set{J})$ is a proper closed subset
of $\set{Y}$. Hence $\set{Y}_{d_Y}$ avoids $\PP(\set{J})$. We can therefore choose $\lambda_{d_Y+1}$
vanishing on $\set{J}$ but nonzero at every point of $\set{Y}_{d_Y}$.
On $\set{E}_{\set{Y}}+\Sym^2(\set{J})$, consider the map
$L\eqdef(c_{\lambda_1},\ldots,c_{\lambda_{d_Y+1}})$.
The successive ranks are $d_W,d_W-1,\ldots,d_W-d_Y$ by
\cref{lem:cuts}, since the last contraction still maps the squares
of the final section onto a spanning set of $\set{W}^{\mathrm{sec}}_{d_Y}$.

Let $m$ denote the dimension of
$\operatorname{im}L/L(\Sym^2(\set{J}))$. Since $\lambda_{d_Y+1}$ vanishes
on $\set{J}$, the last contraction imposes no further condition there.
Using the successive ranks and
$\dim(\set{J}\cap\set{W}^{\mathrm{sec}}_{d_Y})=d_{\mathrm{rem}}$, we obtain
\[
 \begin{aligned}
\ker(L|_{\Sym^2(\set{J})})=\Sym^2(\set{J}\cap\set{W}^{\mathrm{sec}}_{d_Y})\ \ \Longrightarrow\ 
 m=(d_Y+1)d_W-N_2(d_Y)-N_2(d_J)+N_2(d_{\mathrm{rem}}).
 \end{aligned}
\]
The images of the squares on $\set{Y}$ span the quotient, so some $m$
of them form a basis. The corresponding determinant is thus nonzero
for a general tuple. Choose $Z$ generic in $\set{Y}^m$ over an
algebraically closed field of finite transcendence degree over $\CC$
containing $K$ and defining $\vect{\omega},\set{W},\set{Y}$ and the forms.
The tuple contributes $md_Y$ parameters over this field. Since passing
to a smaller ground field cannot decrease the transcendence degree, we have
$\tau_{\overline{K(\vect{\omega},\set{W})}}(Z)\ge md_Y$.
The basis property gives $\dim\set{E}=N_2(d_J)+m$ and
$L(\set{E})=\operatorname{im}L$. Projecting onto the first $i$ factors
preserves this equality for each $i$. Taking successive differences
of the ranks verifies the hypotheses of \eqref{eq:iterated-contractions}.
We may therefore apply \eqref{eq:tuple-balance} with
$w_{\mathrm{rel}}=m$, $\gamma=0$ and
$D=d_{\mathrm{prol}}^{\mathrm{ub}}(N_2(d_J)+m,d_W,d_Y+1)$.
The last term in this prolongation bound is
$M(N_2(d_{\mathrm{rem}}))=N_3(d_{\mathrm{rem}})$. Substitution gives
\begin{equation}\label{eq:conditional-flag-cost}
 \begin{aligned}
 \dim\operatorname{Fib}(\set{U})-\tau_K(\vect{\omega},\set{W})\ge{}&
 (n-d_W)(m-d_W+d_J)+d_W N_2(d_Y)-\binom{d_Y+1}{3}\\
 &-(d_Y+1)N_2(d_J)+N_3(d_J)-N_3(d_{\mathrm{rem}})-d_J(d_U-d_J).
 \end{aligned}
\end{equation}
For $\set{U}=0$, we have $d_J=d_{\mathrm{rem}}=0$ and
$m-d_W=d_Yd_W-N_2(d_Y)$.
Substituting in \eqref{eq:conditional-flag-cost} and using
$\tau_K(\vect{\omega})\le\tau_K(\vect{\omega},\set{W})$ gives \eqref{eq:cost}
by \eqref{eq:component-dimension-cost}.

We now prove \eqref{eq:half-price}. Suppose that $d_U,d_W\le n/2$.
Replacing $d_U$ in \eqref{eq:conditional-flag-cost} by $n/2$ cannot
increase the lower bound. Let $f_{\mathrm{diff}}(j)$ denote the
difference between the resulting bound and the right-hand side of
\eqref{eq:half-price}, with $j=d_J$. The two polynomial pieces correspond
to $d_{\mathrm{rem}}=\max\{j-d_Y,0\}$. For $d_Y\le j\le d_W-1$,
substitution gives
\[
 f_{\mathrm{diff}}(j)=\left(\frac n2-d_W\right)[d_Y(d_W-j-1)+j-d_Y]
 +\frac{2(d_W-j)d_Y(d_Y-1)}3+\frac{(j-d_Y)(j+d_Y-1)}2 .
\]
All three terms are nonnegative since $d_Y\le j\le d_W-1$ and $d_W\le n/2$.
On $[0,d_Y]$, the polynomial extension satisfies
\[
 n-d_W\ge d_W\ge2
 \ \Longrightarrow\ 
 f_{\mathrm{diff}}''(j)=2-(n-d_W)-(d_Y-j)\le0.
\]
Since $f_{\mathrm{diff}}(d_Y)\ge0$, concavity leaves only $j=0$ to check.
At this endpoint, we have
\[
 f_{\mathrm{diff}}(0)=d_Y(d_W-d_Y-1)(n/2-d_W+(d_Y-1)/6)\ge0.
\]
This proves \eqref{eq:half-price}.
\end{proof}

\subsection{Relations among the squares of marked points}\label{subsec:gram-relations}
\begin{lemma}[Square relations among projective points]\label{lem:gram-tuples}
Let $d,w,k$ be positive integers and let $Z\in(\PP^{d-1})^{w+k}$.
Suppose that $\rank\matr{V}_2(Z)=w$ and that any $w$ columns of
$\matr{V}_2(Z)$ are independent. Then we have
\begin{equation}\label{eq:relative-gram}
 (d-1)(w+k)-\tau_K(Z)
 \ge\frac{d(w+1)}2-kw-\frac{(w+1-k)^2}{8k}.
\end{equation}
\end{lemma}
\begin{proof}
Set $m\eqdef w+k$. For each point of $Z$, normalize a fixed nonzero
coordinate to $1$. Scale the representatives by $m$ algebraically
independent scalars over $\overline{K(Z)}$ to obtain the columns of
$\matr{X}=[\,\vect{x}_1,\ldots,\vect{x}_m\,]$. They determine both $Z$
and the scalars, so $\tau_K(\matr{X})=\tau_K(Z)+m$.
Using these columns as representatives in \cref{subsec:notation}, define
\[
 \operatorname{Rel}_2(\matr{X})\eqdef
 \left\{\vect{c}\in\mathbb F^m\ \middle|\
       \sum_{j=1}^m c_j\vect{x}_j^{\otimes2}=0\right\}
 =\ker\matr{V}_2(Z).
\]
Rescaling column $j$ by $t_j\ne0$ scales
the corresponding relation coordinate by $t_j^{-2}$. This kernel has
dimension $m-w=k$, so it contributes at most $kw$ parameters by
\eqref{eq:span-parameters}.
Set $K_0\eqdef\overline{K(\operatorname{Rel}_2(\matr{X}))}$ and choose
a basis of $\operatorname{Rel}_2(\matr{X})$ with entries in $K_0$.
Taking these basis vectors as the diagonals of
$\matr{D}_1,\ldots,\matr{D}_k$, we obtain
\[
 \matr{X}\matr{D}_s\matr{X}^{\mathsf T}=0,\ \ 
 \rank\left(\sum_s a_s\matr{D}_s\right)\ge w+1
 \ \text{if }(a_1,\ldots,a_k)\ne0,
\]
since a nonzero relation involves at least $w+1$ columns.

Adjoin the rows $\vect{v}_i^{\mathsf T}$ of $\matr{X}$ successively
and set $K_i\eqdef\overline{K_{i-1}(\vect{v}_i)}$.
To measure the constraints on the $i$th row, define
\[
 \set{V}^{\mathrm{row}}_i\eqdef\Span\{\matr{D}_s\vect{v}_j\mid 1\le s\le k,\ 1\le j\le i\},
 \  r_i\eqdef\dim\set{V}^{\mathrm{row}}_i,\ 
 \mathsf{cd}_i\eqdef m-\tau_{K_{i-1}}(\vect{v}_i),
\]
with $\set{V}^{\mathrm{row}}_0=0$ and $r_0=0$. With the preceding rows fixed, the equations
$\vect{v}_j^{\mathsf T}\matr{D}_s\vect{v}_i=0$ for $j\le i$
are defined over $K_{i-1}$ in the entries of the $i$th row.
Their gradients at $\vect{v}_i$ are $\matr{D}_s\vect{v}_j$ for $j<i$
and $2\matr{D}_s\vect{v}_i$ for $j=i$. Choose $r_i$ equations with
independent gradients there. By the Jacobian criterion
\cite[Corollary~10.14(b)]{gathmannAG}, their common zero set has
local dimension $m-r_i$ at $\vect{v}_i$. Since it contains the
closure of $\vect{v}_i$ over $K_{i-1}$, we have
$\mathsf{cd}_i\ge r_i$.

Set $\Delta r_i\eqdef r_i-r_{i-1}$. If $\Delta r_i<k$, then the first
$\Delta r_i+1$ vectors $\matr{D}_s\vect{v}_i$ are dependent modulo
$\set{V}^{\mathrm{row}}_{i-1}$. For some $[\vect{a}]\in\PP^{\Delta r_i}$, we therefore have
$\left(\sum_{s=1}^{\Delta r_i+1}a_s\matr{D}_s\right)\vect{v}_i
 \in\set{V}^{\mathrm{row}}_{i-1}$.
For fixed $[\vect{a}]$, the matrix in parentheses has rank at least
$w+1$. Projecting its image to $\mathbb F^m/\set{V}^{\mathrm{row}}_{i-1}$ lowers
the rank by at most $r_{i-1}$. Thus, over
$\overline{K_{i-1}([\vect{a}])}$, the possible rows lie in a linear
space of dimension at most $m-(w+1-r_{i-1})$. Since
$\tau_{K_{i-1}}([\vect{a}])\le\Delta r_i$, \eqref{eq:tower} gives
\[
 \tau_{K_{i-1}}(\vect{v}_i)
 \le\tau_{K_{i-1}}([\vect{a}],\vect{v}_i)
 \le\Delta r_i+m-(w+1-r_{i-1})=m-(w+1-r_i).
\]
Combining the two bounds on the row codimension in this case gives
\[
 \mathsf{cd}_i\ge\max\{r_i,w+1-r_i\}
 \ \Longrightarrow\  \mathsf{cd}_i\ge(w+1)/2.
\]

At the $j$th step with $\Delta r_i=k$, we have
$\mathsf{cd}_i\ge r_i\ge jk$ because the ranks are nondecreasing.
Let $q$ denote the number of such steps. Counting
$\operatorname{Rel}_2(\matr{X})$ once
and then adjoining the rows, we obtain
$\tau_K(\matr{X})\le kw+\sum_{i=1}^d(m-\mathsf{cd}_i)$
by \eqref{eq:tower}. Consequently, we have
\[
 (d-1)m-\tau_K(Z)+kw
 \ge \sum_i \mathsf{cd}_i
 \ge k\binom{q+1}{2}+(d-q)\frac{w+1}2 
 \ge\frac{d(w+1)}2-\frac{(w+1-k)^2}{8k},
\]
where the last inequality follows by completing the square in $q$.
\end{proof}

\subsection{A codimension bound in terms of the quadratic width}\label{sec:gram-estimates}
We combine \eqref{eq:relative-gram} with the contraction bound
\eqref{eq:iterated-contractions}. For $w\ge8$, the function
$k\mapsto kw+w^2/(8k)$ on $k>0$ attains its minimum at $\sqrt{w/8}$.
We therefore set $k_{\mathrm{G}}(w)\eqdef\lfloor\sqrt{w/8}+1/2\rfloor$.
In the next proposition, $n'$ denotes the ambient vector space dimension,
and $N$ provides a common scale for comparing a component with its
hyperplane section.

\begin{proposition}[Codimension in terms of quadratic width]\label{lem:gram-smooth}
Fix integers $w\ge8$, $d_Y\ge0$ and $2\le\ell\le d_W\le n'$,
and set $k\eqdef k_{\mathrm{G}}(w)$. Let $\vect{\omega}$ be an Euler
system on a $K$-defined space of dimension $n'$. Suppose its zero set
contains $\set{Y}$ with vector span $\set{W}$, $\dim\set{W}=d_W$
and $w_{\set{Y}}=w$, where
\begin{enumerate}[nosep,label=\textup{(\alph*)}]
\item\label{item:gram-component} for $d_Y>0$, $\set{Y}$ is an integral
component of dimension $d_Y$,
\item\label{item:gram-points} for $d_Y=0$, $\set{Y}$ consists of $w+k$
distinct points with any $w$ squares independent.
\end{enumerate}
Assume that some $\lambda_1,\ldots,\lambda_\ell\in\set{W}^*$ satisfy
$\rank(c_{\lambda_i}|_{\set{K}_{i-1}})=d_W-i+1$ for $1\le i\le\ell$,
with $\set{K}_0=\set{E}_{\set{Y}}$ and $\set{K}_i$ as in \cref{lem:flag-prolong}.
Let $N\ge n'$ and let $B,X$ be real numbers satisfying
\[
 0\le B\le d_W-\frac{\ell-1}{2},\ \ 
 \sqrt{2w}\le X\le\frac{3N}{5},\ \  B\le\frac{3X}{2}.
\]
Set $\Delta_{\mathrm{span}}\eqdef(n'-d_W)(w/2+k-1/2-d_W)$. Then we have
\begin{equation}\label{eq:abs-gram}
 \mathsf{cd}_K(\vect{\omega})+\left(\ell-d_Y+\frac{N-n'}2\right)w
 \ge\ell B\left(\frac N2-\frac X3\right)-\frac{3(n')^2}{56}
 +\Delta_{\mathrm{span}}.
\end{equation}
\end{proposition}
\begin{proof}
If $d_Y>0$, choose $Z$ generic in $\set{Y}^{w+k}$ over
$\overline{K(\vect{\omega},\set{W})}$, which defines the component.
By \eqref{eq:subtuple-rank} with $j=2$, any $w$ marked squares are independent.
If $d_Y=0$, order the given points. Independence then holds by hypothesis,
and the required transcendence degree bound is automatic.
In either case, we have $\set{E}_Z=\set{E}_{\set{Y}}$ and
$\tau_{\overline{K(\vect{\omega},\set{W})}}(Z)\ge(w+k)d_Y$.
Apply \eqref{eq:tuple-balance} in dimension $n'$ with $\set{U}=0$,
$m=w+k$ and $w_{\mathrm{rel}}=w$. In coordinates on $\set{W}$ over
$\overline{K(\set{W})}$, apply \cref{lem:gram-tuples} with $d=d_W$
and take the right-hand side of \eqref{eq:relative-gram} for $\gamma$. For the prolongation bound, take
$D=d_{\mathrm{prol}}^{\mathrm{ub}}(w,d_W,\ell)$ from
\eqref{eq:iterated-contractions}.
Set $L\eqdef w-\dim\set{K}_\ell=\ell d_W-\binom{\ell}{2}$,
the total dimension lost under contraction. The last term in $D$ is
then $M(w-L)$. The first two contractions give $w\ge2d_W-1$, which
implies $\Delta_{\mathrm{span}}\ge0$ since $k\ge1$.
Substituting in \eqref{eq:tuple-balance} and using
$\tau_K(\vect{\omega})\le\tau_K(\vect{\omega},\set{W})$, we obtain
\[
 \mathsf{cd}_K(\vect{\omega})-\Delta_{\mathrm{span}}
 \ge (1+d_Y)w-D-k(w+n'-1-d_Y)
 +\frac{n'(w+1)}2-\frac{(w+1-k)^2}{8k}.
\]

Set $x\eqdef\sqrt{2w}$. Since $\sqrt{x^2-2L}\le x-L/x$,
\eqref{eq:m-envelope} gives
\[
 M(w-L)\le(w-L)\left(\frac12+\frac x3-\frac{L}{3x}\right)
 +\frac{\sqrt{w/8}}{12}.
\]
Using $|k-\sqrt{w/8}|\le1/2$ for the first estimate and
$L=\ell d_W-\binom{\ell}{2}$ for the second, we obtain
\[
 \begin{aligned}
 kw+\frac{w^2}{8k}
 &=\frac{xw}{2}+\frac wk(k-\sqrt{w/8})^2
 \le\frac{xw}{2}+\frac{w}{4k},\\
 \frac{L}2+d_W\binom{\ell}{2}-\binom{\ell}{3}
 &=\frac{\ell L}2+\frac{\ell(\ell^2-1)}{12}\ge\frac{\ell L}2 .
 \end{aligned}
\]
Substituting these estimates, expanding $(w+1-k)^2$ and discarding
the nonnegative term $kd_Y+1/4-1/(8k)$ gives
\[
 \begin{aligned}
 &\mathsf{cd}_K(\vect{\omega})-\Delta_{\mathrm{span}}
    +\left(\ell-d_Y+\frac{N-n'}2\right)w\\
 &\ \ge w\left(\frac N2-\frac{5x}{6}\right)
 +\frac{xL}{2}+\frac{\ell L}{2}-\frac{L^2}{3x}+\left(6-\frac4k\right)\frac w8+\frac{7k}8
 -\frac{\sqrt{w/8}}{12}-n'(k-1/2).
 \end{aligned}
\]
Since $k-1/2\le\sqrt{w/8}\le3k/2$, the sum of the last four terms,
starting with $(6-4/k)w/8$, is bounded below by
\[
 (6-4/k)(k-1/2)^2+3k/4-n'(k-1/2)
 \ge\tfrac{14}3(k-1/2)^2-n'(k-1/2)\ge-3(n')^2/56 .
\]
For the first inequality, we have $6-4/k\ge14/3$ if $k\ge3$, while
$6-4/k+3k/[4(k-1/2)^2]$ equals $5$ and $14/3$ for $k=1$ and $2$,
respectively. The second follows by completing the square.

Since $x\le3N/5$, we have $N/2-5x/6\ge0$. Replacing $w$ by
$L\le w$ in the first term therefore gives a lower bound.
To compare the resulting sum of the first four terms with
$\ell B(N/2-X/3)$ in \eqref{eq:abs-gram}, we compute
\[
 \begin{aligned}
 &L(N/2-x/3)+\ell L/2-L^2/(3x)-\ell B(N/2-X/3)\\
 &\ =(L-\ell B)\left(\frac N2-\frac X3-\frac L{3X}\right)
 +\ell L\left(\frac12-\frac B{3X}\right)
 +\frac L3(X-x)\left(1-\frac L{xX}\right)\ge0 .
 \end{aligned}
\]
To check the signs, note that $\ell B\le L\le x^2/2$, $x\le X$
and $2B\le3X$. The factors $N/2-X/3-L/(3X)$, $1/2-B/(3X)$ and
$1-L/(xX)$ are therefore at least $(N-X)/2$, $0$ and $1/2$,
respectively.
This proves \eqref{eq:abs-gram}.
\end{proof}

\section{Evaluation matrices and parameter bounds for curves}\label{sec:curves}

\subsection{Evaluation ranks on a general section}\label{subsec:curve-evaluation}
Let $\set{C}\subseteq\PP(\set{A})$ be an integral curve with vector span
$\set{W}$ of dimension $d_W\ge3$. For a general hyperplane $\set{H}\subseteq\set{A}$,
set $\Gamma\eqdef\set{C}\cap\PP(\set{H})$. By \cref{lem:cuts}\ref{item:cut-sections}, the section $\Gamma$
consists of $\deg\set{C}$ distinct points spanning $\PP(\set{W}\cap\set{H})$. Set
$d_{\mathrm{fin}}\eqdef h_\Gamma(1)=\dim(\set{W}\cap\set{H})=d_W-1$.

Since the homogeneous coordinate ring of $\set{C}$ is generated in
degree one, it is \emph{virtually standard} in the sense of
\cite[Definition~2.7]{hknUniform}. By the \emph{uniform position principle}
\cite[Theorem~1.10, equation~(3)]{hknUniform}, subsets of $\Gamma$
of equal size have the same Hilbert function.\footnote{For the
passage from $\CC$ to $\mathbb F$, embed a finitely generated field
of definition of $\set{C}$ over $\mathbb Q$ into $\CC$. On the open
set of reduced sections, failure of the rank conditions is constructible
by minors and projection. Only finitely many degrees matter, since products of linear
forms interpolate all the points in degrees at least $\deg\set{C}-1$.
Field extension preserves the dimension of the exceptional locus.}
Moreover, for each
nonempty $\Gamma'\subseteq\Gamma$ and all $i,j\ge0$, we have
\begin{equation}\label{eq:section-hilbert}
 h_{\Gamma'}(i+j)\ge
 \min\{|\Gamma'|,h_\Gamma(i)+h_\Gamma(j)-1\}.
\end{equation}

Choose an ordering and nonzero representatives of the points of $\Gamma$.
By \eqref{eq:section-hilbert} with $(i,j)=(0,1),(0,2)$, any
$d_{\mathrm{fin}}$ columns of $\matr{V}_1(\Gamma)$ and any $w_\Gamma$
columns of $\matr{V}_2(\Gamma)$ are independent. Taking $i=j=1$ and
$\Gamma'=\Gamma$ gives the lower bound on $w_\Gamma$ below.
The first contraction in \cref{lem:cuts}\ref{item:cut-products} has
rank $d_W$ on $\set{E}_{\set{C}}$ and vanishes on $\set{E}_\Gamma$,
which gives the lower bound on $w_{\set{C}}$. For the upper bound on
$w_{\set{C}}$, apply \eqref{eq:subspace-width-cut} to all quadrics on
$\set{C}$. Together these estimates give
\begin{equation}\label{eq:terminal-curve-invariants}
 \min\{\deg\set{C},2d_{\mathrm{fin}}-1\}\le w_\Gamma\le\deg\set{C},
 \ \  d_W+w_\Gamma\le w_{\set{C}}\le 2w_\Gamma+1 .
\end{equation}

\subsection{Parameters of the span of squares via plane projection}\label{subsec:curve-gram}
For a system $\vect{\omega}$ vanishing on $\set{C}$, set
$K_W\eqdef\overline{K(\set{W})}$. Define
$d_{\mathrm{img}}\eqdef\tau_{K_W}(\set{E}_{\set{C}})$,
the number of parameters of the span of squares once $\set{W}$ is fixed.
Given $\set{W}$ and $\set{E}_{\set{C}}$, the system lies in
$\ker\mu_{\set{E}_{\set{C}}}$. Thus \eqref{eq:tower},
\eqref{eq:span-parameters} and \eqref{eq:system-conditions} give
\begin{equation}\label{eq:curve-codimension}
 \mathsf{cd}_{K}(\vect{\omega})\ge nw_{\set{C}}-\dim\set{P}(\set{E}_{\set{C}})
 -d_W(n-d_W)-d_{\mathrm{img}}.
\end{equation}

Since $\set{C}$ may be singular, we work on its \emph{normalization}
$\nu_{\set{C}}\colon\widetilde{\set{C}}\to\set{C}$, a finite map from a
smooth projective curve that is an isomorphism over the smooth locus
\cite[Tags~0BXR and~0BY3]{stacksProject}.
A \emph{line bundle} is locally a product with a one-dimensional vector
space, and a \emph{global section} selects a vector in each fiber
algebraically. The \emph{pullback} along $\nu_{\set{C}}$ assigns to
each point of $\widetilde{\set{C}}$ the fiber over its image
\cite[Chapter~II, \S\S5--7]{hartshorne1977algebraic}.
For the $m$th tensor power of the hyperplane bundle, set
$\set{L}_m\eqdef H^0(\widetilde{\set{C}},\nu_{\set{C}}^*\mathcal O_{\set{C}}(m))$.
The pullback has degree $m\deg\set{C}$. The coordinate sections in $\set{L}_1$ have no
common zero, and their pairwise products span a $w_{\set{C}}$-dimensional
subspace of $\set{L}_2$.

\begin{lemma}[Squares of sections]\label{lem:square-preimage}
For any linear subspace $\set{B}_{\mathrm{sq}}\subseteq\set{L}_2$, we have
\begin{equation}\label{eq:square-preimage}
 \dim\{f\in\set{L}_1\mid f^2\in\set{B}_{\mathrm{sq}}\}
 \le (\dim\set{B}_{\mathrm{sq}}+1)/2.
\end{equation}
\end{lemma}
\begin{proof}
Let $\set{X}$ be an irreducible component of maximal dimension in
\eqref{eq:square-preimage}. If $\dim\set{X}=0$, the bound is immediate.
Otherwise, consider the map
\[
 \set{X}\times\set{X}\longrightarrow\set{B}_{\mathrm{sq}},\ \ 
 (f,g)\longmapsto f^2-g^2=(f-g)(f+g).
\]
A general pair has nonzero image, since $f^2=g^2$ implies $f=\pm g$.
For a fixed nonzero image, its divisor of zeros can be split between
$f-g$ and $f+g$ in only finitely many ways. Two sections with the same
divisor of zeros differ by a scalar, since their ratio is regular and
hence constant \cite[Tag~04L2(4)]{stacksProject}. Thus each splitting
determines the two factors up to reciprocal nonzero scalars.
Since the factors determine $(f,g)$, every nonzero fiber has dimension
at most one. The fiber dimension theorem now gives
$2\dim\set{X}\le\dim\set{B}_{\mathrm{sq}}+1$.
\end{proof}

\begin{proposition}[Curve parameters in a fixed span]\label{prop:curve-family}
Let $\set{C}$ and $d_{\mathrm{img}}$ be as in \eqref{eq:curve-codimension}.
If $\deg\set{C}\le w_\Gamma+d_W-2$ and $2w_{\set{C}}\ge25$, then we have
\begin{equation}\label{eq:curve-matrix-parameters}
 d_{\mathrm{img}}+4\le
 \frac{d_Ww_{\set{C}}}{2}
 +\sqrt{2w_{\set{C}}}\left(\deg\set{C}+1-\frac{w_{\set{C}}}{2}\right)
 +\frac{d_W}{2}.
\end{equation}
\end{proposition}

\begin{proof}
Let $g$ denote the genus of $\widetilde{\set{C}}$, and set
$p\eqdef\lfloor\sqrt{2w_{\set{C}}}\rfloor$.
Since $25\le2w_{\set{C}}\le d_W(d_W+1)$, we have $5\le p\le d_W$.
Choose general coordinates $\varphi_1,\ldots,\varphi_{d_W}$ over
$K_W$ on the fixed span as in \cref{subsec:families}.
For $r=d_W-1,\ldots,3$, project from a general point of $\PP^r$
outside the curve to $\PP^{r-1}$. Since $1<r-1$, each projection is
an isomorphism over a neighborhood of the image of a fixed smooth point \cite[Tag~0B1Q(1)]{stacksProject}. Thus projection
onto the first three coordinates is birational onto a plane curve
$\set{D}$ of geometric genus $g$. The three sections have no common
zero, so $\mathcal O_{\set{D}}(1)$ pulls back to $\mathcal O_{\set{C}}(1)$
and $\deg\set{D}=\deg\set{C}$.

Normalize a nonzero coefficient of the plane equation to $1$ and
let $K_3$ be the algebraic closure in $\mathbb F$ of the field
generated over $K_W$ by the normalized coefficients. By
\cite[Lemma~2.6 and Proposition~2.7]{christ2023severi} for $\PP^2$,
the integral plane curves of degree $\deg\set{C}$ and geometric genus
$g$ form a locally closed locus of dimension $3\deg\set{C}+g-1$.
It contains the coefficient point of $\set{D}$ and all its conjugates
over $K_W$. These conjugates are dense in the smallest $K_W$-closed
set containing the point. Indeed, every nonempty open subset of this
set contains a point generic over $K_W$ by \cref{subsec:families},
and the induced isomorphism of coefficient fields over $K_W$ extends
to an automorphism of $\mathbb F$ by completing transcendence bases.
Taking the closure of the plane curve locus therefore gives
$\operatorname{trdeg}_{K_W}K_3\le3\deg\set{C}+g-1$.

Let $\nu_0\colon\widetilde{\set{D}}_0\to\set{D}_0$ be the normalization
of the plane curve over $K_3$ given by this equation. Since $K_3$
has characteristic zero, $\widetilde{\set{D}}_0\times_{K_3}\mathbb F$
is a smooth projective model of $\set{D}$. The birational projection
therefore identifies this model with $\widetilde{\set{C}}$
\cite[Tags~0BY1 and~0BY3]{stacksProject}.
By the pullback identity above and flat base change
\cite[Tag~02KH(2)]{stacksProject}, we have
\[
 H^0\bigl(\widetilde{\set{D}}_0,\nu_0^*\mathcal O_{\set{D}_0}(m)\bigr)
 \otimes_{K_3}\mathbb F\simeq\set{L}_m
 \ \ (m=1,2).
\]
In bases induced from $K_3$, multiplication of sections is defined
over $K_3$. As pullbacks of the plane coordinates, the first
three sections add no parameters over $K_3$.

For $j>3$, adjoin the coordinates of $\varphi_j$ to $K_{j-1}$ and
denote the algebraic closure of the resulting field in $\mathbb F$
by $K_j$. The map
$Q\mapsto Q(\varphi_1,\ldots,\varphi_{d_W})$ is defined over
$K_{d_W}$ and has kernel $I_{\PP(\set{W})}(\set{C})_2$.
By \eqref{eq:hilbert-evaluation}, the annihilator of this kernel is
$\set{E}_{\set{C}}$. Thus $\set{E}_{\set{C}}$ is defined over $K_{d_W}$,
which gives $d_{\mathrm{img}}\le\operatorname{trdeg}_{K_W}K_{d_W}$.

Taking $\Gamma'=\Gamma$ and $(i,j)=(1,2)$ in \eqref{eq:section-hilbert}
and using $\deg\set{C}\le w_\Gamma+d_W-2$, we obtain
$h_\Gamma(3)=\deg\set{C}$. Multiplication by a linear form nonzero
at every point of $\Gamma$ preserves surjectivity, so we also have
$h_\Gamma(m)=\deg\set{C}$ for all $m\ge3$.
Since $\Gamma$ lies in the smooth locus of $\set{C}$, its points lift
uniquely to the normalization. Ambient forms already realize arbitrary
values at these points, so evaluation on $\set{L}_m$ is onto.
The cutting form vanishes simply at the lifted points and nowhere
else, so the kernel consists of its products with sections in
$\set{L}_{m-1}$.
Following Castelnuovo's section argument \cite[\S1, p.~188]{eisenbud1993higher},
we obtain $\dim\set{L}_m-\dim\set{L}_{m-1}=\deg\set{C}$ for $m\ge3$.
Summing these equalities and applying Riemann--Roch
\cite[Chapter~IV, Theorem~1.3]{hartshorne1977algebraic} for sufficiently
large $m$, we obtain
$\dim\set{L}_2=\dim\set{L}_m-(m-2)\deg\set{C}=2\deg\set{C}+1-g$.
Applying \cref{lem:square-preimage} with $\set{B}_{\mathrm{sq}}=\set{L}_2$
gives $\dim\set{L}_1\le\deg\set{C}+1-g/2$. Combining the bound for $K_3$
with the contribution of the next $p-3$ sections, we obtain
\[
 \begin{aligned}
 \operatorname{trdeg}_{K_W}K_p
 &\le 3\deg\set{C}+g-1+(p-3)(\deg\set{C}+1-g/2)\\
 &=p(\deg\set{C}+1)-4-(p-5)g/2\le p(\deg\set{C}+1)-4.
 \end{aligned}
\]

Let $\set{V}_j$ denote the span of the first $j$ sections and
$\set{V}_j^2$ the span of their pairwise products. Set
$w_j\eqdef\dim\set{V}_j^2$ and $\Delta w_j\eqdef w_j-w_{j-1}$.
Since $\set{V}_{d_W}^2$ is the image of $\Sym^2(\set{W}^*)$ in
$\set{L}_2$, we have $w_{d_W}=w_{\set{C}}$.
For each $j>p$, first choose coordinates for which $w_j$ is maximal.
Since $N_2(j)>w_{\set{C}}$, the first $j$ sections satisfy a nonzero
quadratic relation. Keeping $\set{V}_j$ fixed, we may change its
basis so that the last dual basis vector lies outside the zero set
of this quadratic form on $\set{V}_j^*$. The coefficient of
$\varphi_j^2$ is then nonzero, so omitting this square preserves
the maximal rank. The nonvanishing of a minor of that rank gives a
nonempty open condition on the ordered basis. Since the space of
bases is irreducible, we can impose these conditions for all $j>p$
together with the projection conditions when choosing the initial
basis over $K_W$.
Consequently, we have
\[
 \varphi_j^2\in\set{V}_{j-1}^2+\varphi_j\set{V}_{j-1},\ \ 
 \dim\bigl((\set{V}_{j-1}^2+\varphi_j\set{V}_{j-1})/\set{V}_{j-1}^2\bigr)
 =\Delta w_j\le j-1.
\]
For $h\in\set{V}_{j-1}$, we have $h^2\in\set{V}_{j-1}^2$.
Expanding the square modulo this space, we obtain
\[
 (\varphi_j+h)^2\in\set{V}_{j-1}^2
 \ \Longleftrightarrow\ 
 2\varphi_jh\equiv-\varphi_j^2\pmod{\set{V}_{j-1}^2}.
\]
The preceding relation shows that this affine linear system is
consistent, and the image of multiplication by $\varphi_j$ modulo
$\set{V}_{j-1}^2$ has dimension $\Delta w_j$.
A solution $h\in\set{V}_{j-1}$ generic over $K_j$ therefore contributes
$j-1-\Delta w_j$ parameters. Since $K_j$ is algebraic over
$K_{j-1}(\varphi_j)$ and the pairs $(\varphi_j,h)$ and
$(\varphi_j+h,h)$ generate the same field over $K_{j-1}$, we may
count the latter pair instead. Applying \eqref{eq:square-preimage}
to $\varphi_j+h$ with $\set{B}_{\mathrm{sq}}=\set{V}_{j-1}^2$ and
using $\dim\set{V}_{j-1}=j-1$ for $h$, we obtain
\[
 \operatorname{trdeg}_{K_{j-1}}K_j+j-1-\Delta w_j
 \le (w_{j-1}+1)/2+j-1 .
\]
With the convention $\Delta w_{d_W+1}=0$, we have
$w_{j-1}+\Delta w_j+\Delta w_{j+1}\le w_{\set{C}}$ for $p<j\le d_W$.
It follows that
\[
 2\operatorname{trdeg}_{K_{j-1}}K_j
 \le w_{j-1}+1+2\Delta w_j
 \le w_{\set{C}}+1+\Delta w_j-\Delta w_{j+1}.
\]
Summing over $p<j\le d_W$ and using \eqref{eq:tower}, we obtain
\[
 2\operatorname{trdeg}_{K_p}K_{d_W}
 \le(d_W-p)(w_{\set{C}}+1)+\Delta w_{p+1}
 \le(d_W-p)(w_{\set{C}}+1)+p .
\]
Here $\Delta w_{p+1}\le p$ if $p<d_W$, and $\Delta w_{p+1}=0$ if
$p=d_W$. Adding the bound for $K_p$ yields
\[
 d_{\mathrm{img}}+4\le d_W(w_{\set{C}}+1)/2
 +p(\deg\set{C}+1-w_{\set{C}}/2).
\]
By \eqref{eq:terminal-curve-invariants}, the coefficient of $p$ is at
least $1/2$. Replacing $p$ by $\sqrt{2w_{\set{C}}}$ therefore proves
\eqref{eq:curve-matrix-parameters}.
\end{proof}

\section{A codimension bound for components with large vector spans}\label{sec:absolute}

Let $\set{Y}$ be a component of $\operatorname{Zeros}(\vect{\omega})$
of dimension $d_Y>0$ with vector span $\set{W}$. Set
$\varepsilon_n\eqdef1/n$ and define
\begin{equation}\label{eq:normalized-dimensions}
 \widehat d_Y\eqdef\frac{d_Y}{n},\ 
 \widehat d_{\mathrm{avg}}\eqdef\frac{1}{nd_Y}\sum_{i=1}^{d_Y}(d_W-i)
 =\frac{2d_W-d_Y-1}{2n},\ 
 \widehat{\mathsf{cd}}_{\mathrm{abs}}
 \eqdef\frac{\mathsf{cd}_{K}(\vect{\omega})}{d_Yn^2}.
\end{equation}
Dividing \eqref{eq:cost} by $d_Yn^2$ and completing the square in $d_W/n$ gives
\begin{equation}\label{eq:normalized-component}
 \widehat{\mathsf{cd}}_{\mathrm{abs}}
 \ge \widehat d_{\mathrm{avg}}(1-\widehat d_{\mathrm{avg}})+\frac{(\widehat d_Y+\varepsilon_n)(\widehat d_Y+5\varepsilon_n)}{12}.
\end{equation}

The correction term in \eqref{eq:cost} contains the factor $n-d_W$
and therefore vanishes when $\set{W}=\set{A}$. To cover this case
as well, we derive a bound that is uniform for $d_W>3n/5$.
In \cref{sec:closing}, we will use \eqref{eq:normalized-component}
to show that the relevant component satisfies this span condition.
All decimals below denote exact rational numbers. Set
\begin{equation}\label{eq:wide-thresholds}
 C_n\eqdef0.18n^2+0.45n,\ \  \widehat C_n\eqdef C_n/n^2.
\end{equation}

\begin{proposition}[Codimension for a component with a large span]\label{thm:absolute-wide}
Let $n\ge9$ and let $\set{Y}$ be a component of
$\operatorname{Zeros}(\vect{\omega})$ with vector span $\set{W}$.
If $1\le d_Y<2n/5$ and $d_W>3n/5$, then we have
\begin{equation}\label{eq:absolute-wide}
 \mathsf{cd}_{K}(\vect{\omega})
 \ge d_Y C_n.
\end{equation}
\end{proposition}
\begin{proof}
Suppose that \eqref{eq:absolute-wide} fails. Among all admissible
fields $K$, systems $\vect{\omega}$ and components $\set{Y}$, choose
a counterexample with the smallest possible $n$. By \eqref{eq:normalized-dimensions} and
\eqref{eq:wide-thresholds}, we have $\widehat{\mathsf{cd}}_{\mathrm{abs}}<\widehat C_n$.
Since $t(1-t)\ge2/9$ on $[1/3,2/3]$, the hypotheses and
\eqref{eq:normalized-component} give
\[
 \widehat d_{\mathrm{avg}}>3/5-1/5-1/18>1/3,\ 
 \widehat d_{\mathrm{avg}}(1-\widehat d_{\mathrm{avg}})<\widehat C_n-\varepsilon_n^2<2/9
 \ \Longrightarrow\  \widehat d_{\mathrm{avg}}>2/3.
\]
To sharpen this to $\widehat d_{\mathrm{avg}}\ge0.70$, we use the
decrease of $t(1-t)$ on $[1/2,1]$. For $d_Y\ge2$, the second term
on the right of \eqref{eq:normalized-component} is at least
$1.75\varepsilon_n^2$, so we obtain
\[
 \widehat d_{\mathrm{avg}}(1-\widehat d_{\mathrm{avg}})
 <0.18+0.45\varepsilon_n-1.75\varepsilon_n^2
 \le0.18+0.45/9-1.75/81<0.21,
\]
since $0.45-3.5\varepsilon_n>0$ on $[0,1/9]$. For $d_Y=1$ and $n\ge13$,
we have $\widehat C_n-\varepsilon_n^2<0.21$. In both cases, we obtain
\[
 \widehat d_{\mathrm{avg}}>2/3,\  \widehat d_{\mathrm{avg}}(1-\widehat d_{\mathrm{avg}})<0.21
 \ \Longrightarrow\  \widehat d_{\mathrm{avg}}>0.70.
\]
For $d_Y=1$ and $9\le n\le12$, integrality gives
$n\widehat d_{\mathrm{avg}}=d_W-1\ge\lfloor2n/3\rfloor+1\ge0.70n.$ 

Take a general $K$-hyperplane $\set{H}_1$ and the internal restriction
$\vect{\omega}_1$. For $d_Y>1$, the section $\set{Y}_1$ is a component
of $\operatorname{Zeros}(\vect{\omega}_1)$ by \cref{lem:curve-jets}.
For $d_Y=1$, choose the cut to satisfy \eqref{eq:section-hilbert} as well.
With the notation of \eqref{eq:normalized-dimensions},
\eqref{eq:section-cost} gives
\begin{equation}\label{eq:abs-one}
 \mathsf{cd}_{K}(\vect{\omega})\ge
 \mathsf{cd}_{K}(\vect{\omega}_1)+w_{\set{Y}_1}+nd_Y\widehat d_{\mathrm{avg}}.
\end{equation}

\smallskip\noindent\textit{Reduction to curves.}
Suppose $d_Y\ge2$. By \cref{lem:cuts}, we have
\[
 \dim\set{Y}_1=d_Y-1,\  \dim(\set{W}\cap\set{H}_1)=d_W-1
 \ \xRightarrow{\ \eqref{eq:cut-width-lower}\ }\ 
 w_{\set{Y}_1}\ge\sum_{j=1}^{d_Y}(d_W-j)=nd_Y\widehat d_{\mathrm{avg}}.
\]
When $n=9$, the section lies in ambient dimension $8$, outside the
range of \eqref{eq:absolute-wide}. We therefore apply
\cref{lem:component}\ref{item:component-absolute} to $\vect{\omega}_1$.
Combining \eqref{eq:cost} and \eqref{eq:abs-one} gives
\[
 \mathsf{cd}_{K}(\vect{\omega})\ge
 2\sum_{j=1}^{d_Y}(d_W-j)+A_8(d_Y-1)
 +(d_Y-1)(9-d_W)(d_W-d_Y-1).
\]
Since $d_Y<18/5$ and $\widehat d_{\mathrm{avg}}>2/3$, the only possible pairs
$(d_Y,d_W)$ are $(2,8),(2,9),(3,9)$. By \eqref{eq:component-dimension-cost}
and \eqref{eq:wide-thresholds}, the respective bounds $39,38,65$
all exceed $d_Y C_9=18.63d_Y$.

Now suppose $n\ge10$. The section satisfies
\[
 d_W-1=n\widehat d_{\mathrm{avg}}+(d_Y-1)/2>3(n-1)/5,\ \ 
 1\le d_Y-1<2(n-1)/5 .
\]
Thus both hypotheses of \cref{thm:absolute-wide} hold in dimension
$n-1\ge9$. By minimality of $n$, we may apply \eqref{eq:absolute-wide}
to $\vect{\omega}_1$ to obtain
$\mathsf{cd}_{K}(\vect{\omega}_1)\ge(d_Y-1)C_{n-1}$.

If $w_{\set{Y}_1}>0.18(n-1)^2$, substituting this width bound,
the preceding codimension bound and $\widehat d_{\mathrm{avg}}\ge0.70$
into \eqref{eq:abs-one} and expanding $C_{n-1}$ gives
\[
 \mathsf{cd}_{K}(\vect{\omega})-d_Y C_n
 >(0.34d_Y-0.45)n+0.45-0.27d_Y>0.
\]
If $w_{\set{Y}_1}\le0.18(n-1)^2$, apply
\cref{lem:gram-smooth}\ref{item:gram-component} to $\vect{\omega}_1$ with
$(n',N)=(n-1,n-1)$, component dimension $d_Y-1$ and $\ell=d_Y$.
The contraction ranks follow from \cref{lem:cuts}\ref{item:cut-products}.
The preceding width estimate gives $w_{\set{Y}_1}\ge nd_Y\widehat d_{\mathrm{avg}}>8$.
Take $X=0.60(n-1)$ and $B=0.70n$ in \eqref{eq:abs-gram}.
By the upper bound on $w_{\set{Y}_1}$, we have $\sqrt{2w_{\set{Y}_1}}\le X$.
Since $n\ge10$ and $\widehat d_{\mathrm{avg}}\ge0.70$, we also have
$B\le\min\{3X/2,n\widehat d_{\mathrm{avg}}\}$.
Here $n\widehat d_{\mathrm{avg}}$ is the mean contraction rank.
The left-hand side of \eqref{eq:abs-gram} is exactly
$\mathsf{cd}_{K}(\vect{\omega}_1)+w_{\set{Y}_1}$. Using this estimate
in \eqref{eq:abs-one} and dividing by $d_Yn^2$, we obtain
\[
 \widehat{\mathsf{cd}}_{\mathrm{abs}}\ge
 0.21(1-\varepsilon_n)-\frac{3(1-\varepsilon_n)^2}{56d_Y}
 +0.70\varepsilon_n
 \ge0.21-\frac3{112}+0.49\varepsilon_n>\widehat C_n .
\]
This rules out $d_Y\ge2$.

\smallskip\noindent\textit{Curves and their finite sections.}
It remains to treat $d_Y=1$. Write $\set{C}=\set{Y}$ and $\Gamma=\set{Y}_1$
as in \cref{sec:curves}.
Since $d_{\mathrm{fin}}$ and $n$ are integers, we have
\[
 d_{\mathrm{fin}}=d_W-1=n\widehat d_{\mathrm{avg}}>2n/3
 \ \Longrightarrow\  3d_{\mathrm{fin}}\ge2n+1.
\]
Combining this integer bound with \eqref{eq:abs-one} gives
\begin{equation}\label{eq:small-ambient-range}
 d_{\mathrm{fin}}\ge\lceil 2(n-1)/3+1\rceil\ge7,\ \ 
 w_\Gamma+d_{\mathrm{fin}}\le\mathsf{cd}_{K}(\vect{\omega})<C_n .
\end{equation}

The number $\deg\set{C}-w_\Gamma$ of independent square relations
determines whether we apply \cref{prop:curve-family} or \cref{lem:gram-smooth}.
To separate the two cases, set $\xi_\Gamma\eqdef\sqrt{2(w_\Gamma+d_W)}$.
By \eqref{eq:small-ambient-range} and $w_\Gamma\ge d_W-1$ from
\eqref{eq:terminal-curve-invariants}, we have
\begin{equation}\label{eq:xi-section-bounds}
 \begin{gathered}
 \sqrt{4d_W-2}\le \xi_\Gamma<\sqrt{2(C_n+1)}\le0.6n+0.9<d_W,\ \
 \sqrt{2w_\Gamma}\le\xi_\Gamma-1.
 \end{gathered}
\end{equation}
Indeed, the first line gives $1<\xi_\Gamma<d_W$, so the second
follows from $(\xi_\Gamma-1)^2-2w_\Gamma=2d_W+1-2\xi_\Gamma>0$.
Write $\mathsf{cd}_W\eqdef n-d_W=(n-1)-d_{\mathrm{fin}}$ for the codimension of $\set{W}$ in $\set{A}$.
By \eqref{eq:small-ambient-range}, we obtain $3\mathsf{cd}_W\le n-4$.

\smallskip\noindent\textit{Few relations.}
Suppose $\deg\set{C}+1\le w_\Gamma+(\xi_\Gamma+1)/4$.
Since $(\xi_\Gamma+1)/4\le d_W-1$, the hypothesis of this case gives
$\deg\set{C}\le w_\Gamma+d_W-2$. Moreover, by
\eqref{eq:terminal-curve-invariants}, we have
$w_{\set{C}}\ge w_\Gamma+d_W\ge15$. Thus both hypotheses of
\cref{prop:curve-family} hold.
We next use \eqref{eq:iterated-contractions} with $\ell=2$
to bound the prolongation term in \eqref{eq:curve-codimension}.
The required contraction ranks follow from
\cref{lem:cuts}\ref{item:cut-products}, so we obtain
\[
 nw_{\set{C}}-\dim\set{P}(\set{E}_{\set{C}})\ge(n-2)w_{\set{C}}+d_W-M(w_{\set{C}}-2d_W+1).
\]
Since $w_{\set{C}}\le N_2(d_W)$, comparison of squares gives
\[
 \sqrt{2w_{\set{C}}}\le 2d_W-\tfrac58
 \ \Longrightarrow\ 
 \sqrt{1+8(w_{\set{C}}-2d_W+1)}\le2(\sqrt{2w_{\set{C}}}-1).
\]
Since $w_{\set{C}}-2d_W+1\ge0$ by \eqref{eq:cut-width-lower},
\eqref{eq:m-envelope} now gives
\[
 M(w_{\set{C}}-2d_W+1)
 \le\frac{(w_{\set{C}}-2d_W+1)(1+2\sqrt{2w_{\set{C}}})}{6}.
\]
Using $\deg\set{C}+1\le w_\Gamma+(\xi_\Gamma+1)/4$ in
\eqref{eq:curve-matrix-parameters} and substituting both bounds
into \eqref{eq:curve-codimension} gives
$\mathsf{cd}_{K}(\vect{\omega})\ge B_{\mathrm{curve}}(w_{\set{C}})$, where
\[
 B_{\mathrm{curve}}(w)\eqdef
 \left(n-\frac{d_W}2-\frac{13}6\right)w
 +\sqrt{2w}\left(\frac w6+\frac{2d_W}3-\frac7{12}-w_\Gamma-\frac{\xi_\Gamma}4\right)
 +\frac{5d_W}6+\frac{23}6-d_W(n-d_W).
\]
For $w\ge w_\Gamma+d_W$, we have
\[
 \sqrt{2w}\ge\xi_\Gamma,\  w_\Gamma<\frac{\xi_\Gamma^2}{2}
 \ \Longrightarrow\ 
 \frac{w_\Gamma+\xi_\Gamma/4}{\sqrt{2w}}<\frac{\xi_\Gamma}{2}+\frac14.
\]
Holding $w_\Gamma,\xi_\Gamma$ fixed and using \eqref{eq:xi-section-bounds}, we obtain
\[
\begin{aligned}
 B_{\mathrm{curve}}'(w)
 =n-\frac{d_W}{2}-\frac{13}{6}+\frac{\sqrt{2w}}4
   +\frac{2d_W/3-7/12-w_\Gamma-\xi_\Gamma/4}{\sqrt{2w}}
 >\frac n2-\frac{13}6-\frac{\xi_\Gamma}4-\frac14
 >0.
\end{aligned}
\]
Since $B_{\mathrm{curve}}$ is increasing for $w\ge w_\Gamma+d_W$
and $w_{\set{C}}\ge w_\Gamma+d_W$, it suffices to evaluate it at
$w=w_\Gamma+d_W=\xi_\Gamma^2/2$. Substituting
$w_\Gamma=\xi_\Gamma^2/2-d_W$, we obtain
\[
 \mathsf{cd}_{K}(\vect{\omega})-C_n\ge B_{\mathrm{curve}}(w_\Gamma+d_W)-C_n=\Psi(\xi_\Gamma),
\]
where
\[
 \Psi(\xi)\eqdef\left(n-\frac{d_W}2-\frac83-\frac{5\xi}6\right)\frac{\xi^2}2
 +\left(\frac{5d_W}3-\frac7{12}\right)\xi+\frac{5d_W}6+\frac{23}6-d_W(n-d_W)-C_n .
\]
Since $\Psi'(0)=5d_W/3-7/12>0$ and the leading coefficient of the
quadratic $\Psi'$ is $-5/4$, the function $\Psi$ first increases and
then decreases on the positive half-line. Its minimum on
$[\sqrt{4d_W-2},0.6n+0.9]$ is therefore attained at an endpoint.
At $\xi=\sqrt{4d_W-2}$, the inequality $d_W>2n/3+1$ gives
\[
 \Psi(\xi)=(d_W-1)n-4d_W+13/2+\xi/4-C_n
 >\tfrac23 n^2-\tfrac83 n+\tfrac52-C_n>0
\]
for $n\ge9$. At the other endpoint, substitute $d_W=n-\mathsf{cd}_W$, where
$3\mathsf{cd}_W\le n-4$ by \eqref{eq:small-ambient-range}.
Expanding and completing the square, we obtain
\[
 \begin{aligned}
 \Psi(0.6n+0.9)
 &=\frac{41n^2}{200}-\frac{187n}{600}+\frac{4619}{2400}
 +\mathsf{cd}_W\left[\left(\frac{3n}{10}-\frac{173}{60}\right)^2-\frac{94}{9}\right]
 +\mathsf{cd}_W^2\\
 &>3(n-4)-10.5\mathsf{cd}_W+3\mathsf{cd}_W-9/4
 \ge(n-8.5)/2>0 .
 \end{aligned}
\]
Indeed, the quadratic $41n^2/200-187n/600+4619/2400$ exceeds $3(n-4)$
at $n=9$ and has derivative greater than $3$ for $n\ge9$.
We also used $\mathsf{cd}_W^2\ge3\mathsf{cd}_W-9/4$ and
$3\mathsf{cd}_W\le n-4$. It follows that
$\mathsf{cd}_{K}(\vect{\omega})>C_n$, contrary to \eqref{eq:small-ambient-range}.

\smallskip\noindent\textit{Many relations.}
It remains to consider $\deg\set{C}+1>w_\Gamma+(\xi_\Gamma+1)/4$.
Since $\xi_\Gamma>3$, we obtain
\[
 \deg\set{C}>w_\Gamma
 \ \xRightarrow{\ \eqref{eq:terminal-curve-invariants}\ }\ 
 w_\Gamma\ge2d_{\mathrm{fin}}-1
 \ \xRightarrow{\ \eqref{eq:small-ambient-range}\ }\ 
 3d_{\mathrm{fin}}-1<C_n.
\]
For $n=9$, however, we have $3d_{\mathrm{fin}}-1\ge20>C_9=18.63$
by \eqref{eq:small-ambient-range}. We may therefore assume that $n\ge10$.
Using $d_{\mathrm{fin}}=n\widehat d_{\mathrm{avg}}\ge0.70n$ in
\eqref{eq:small-ambient-range} gives the upper bound for $w_\Gamma$.
Combining this with \eqref{eq:xi-section-bounds}, the definition of
$k_{\mathrm{G}}$ and the hypothesis of this case, we obtain
\begin{equation}\label{eq:curve-width-interval}
\begin{gathered}
 2d_{\mathrm{fin}}-1\le w_\Gamma<C_n-d_{\mathrm{fin}}
 \le0.18n^2-0.25n,\ \
 k_{\mathrm{G}}(w_\Gamma)\le\frac{\sqrt{2w_\Gamma}+2}{4}
 \le\frac{\xi_\Gamma+1}{4}<\deg\set{C}-w_\Gamma+1.
\end{gathered}
\end{equation}
Since $\deg\set{C}-w_\Gamma$ and $k_{\mathrm{G}}(w_\Gamma)$ are integers,
the second line of \eqref{eq:curve-width-interval} allows us to choose
an ordered tuple $Z$ of $w_\Gamma+k_{\mathrm{G}}(w_\Gamma)$ distinct points
of $\Gamma$. Let $\vect{z}_i$ denote a nonzero representative of the
$i$th point.
By \eqref{eq:section-hilbert}, any $w_\Gamma$ squares are independent
and any $d_{\mathrm{fin}}$ representatives span $\set{W}\cap\set{H}_1$.
Choose a form $\lambda_{\Gamma,1}$ on this span with
$\ker\lambda_{\Gamma,1}=\Span\{\vect{z}_i\mid i<d_{\mathrm{fin}}\}$.
It follows that $\lambda_{\Gamma,1}(\vect{z}_i)\ne0$ for $i\ge d_{\mathrm{fin}}$.
By \eqref{eq:curve-width-interval}, at least
$w_\Gamma-(d_{\mathrm{fin}}-1)\ge d_{\mathrm{fin}}$ points remain
after the first $d_{\mathrm{fin}}-1$ points are removed.
Since their representatives span $\set{W}\cap\set{H}_1$ and
$\lambda_{\Gamma,1}$ is nonzero on each of them, we obtain
\[
 c_{\lambda_{\Gamma,1}}(\set{E}_Z)=\set{W}\cap\set{H}_1,\ \ 
 \Span\{\vect{z}_i^{\otimes2}\mid i<d_{\mathrm{fin}}\}
 \subseteq\ker(c_{\lambda_{\Gamma,1}}|_{\set{E}_Z})\subseteq\Sym^2(\ker\lambda_{\Gamma,1}).
\]
The first $d_{\mathrm{fin}}-1$ representatives form a basis of
$\ker\lambda_{\Gamma,1}$. Contraction by a general $\lambda_{\Gamma,2}$
maps their squares to nonzero multiples of these basis vectors.
The two inclusions above thus give successive contraction ranks
$d_{\mathrm{fin}}$ and $d_{\mathrm{fin}}-1$.

We apply \cref{lem:gram-smooth}\ref{item:gram-points} to
$\vect{\omega}_1$ and the finite set underlying $Z$ with
$(n',N)=(n-1,n)$ and $\ell=2$. Since $\set{E}_Z\subseteq\set{E}_\Gamma$
and any $w_\Gamma$ marked squares are independent, this set has
quadratic width $w_\Gamma$. Its vector span has dimension $d_{\mathrm{fin}}$.
Set $X=0.60n-0.40$ and
$B=\min\{d_{\mathrm{fin}}-1/2,0.90n-0.60\}$.
By \eqref{eq:curve-width-interval}, we have
$2w_\Gamma<0.36n^2-0.50n<X^2$.
For these choices, we also have $0<X\le3n/5$ and
$0\le B\le\min\{d_{\mathrm{fin}}-1/2,3X/2\}$.
Since $w_\Gamma\ge2d_{\mathrm{fin}}-1\ge13$, we have
$k_{\mathrm{G}}(w_\Gamma)\ge1$. Recalling that
$\mathsf{cd}_W=(n-1)-d_{\mathrm{fin}}$, we obtain
\[
 \Delta_{\mathrm{span}}\ge\mathsf{cd}_W
 \left(\frac{w_\Gamma+1}{2}-d_{\mathrm{fin}}\right).
\]
The coefficient of $w_\Gamma$ on the left of \eqref{eq:abs-gram}
is $2+(N-n')/2=5/2$. Substituting the resulting bound for
$\mathsf{cd}_K(\vect{\omega}_1)$ into \eqref{eq:abs-one} leaves
$(1-5/2)w_\Gamma=-3w_\Gamma/2$. Since $2(n/2-X/3)>0.60n+0.26$,
we conclude that
\begin{equation}\label{eq:finite-comparison}
\begin{aligned}
 \mathsf{cd}_K(\vect{\omega})+\frac{3(n-1)^2}{56}
 &\ge (0.60n+0.26)B+d_{\mathrm{fin}}-\frac{3w_\Gamma}{2}
 +\mathsf{cd}_W
 \left(\frac{w_\Gamma+1}{2}-d_{\mathrm{fin}}\right).
\end{aligned}
\end{equation}
By \eqref{eq:curve-width-interval}, we have
$(w_\Gamma+1)/2-d_{\mathrm{fin}}\ge0$ and $w_\Gamma<C_n-d_{\mathrm{fin}}$.
If $\mathsf{cd}_W\le1$, we may omit the last term in
\eqref{eq:finite-comparison} and use $d_{\mathrm{fin}}\ge n-2$.
This bounds the right-hand side from below by
\[
 (0.60n+0.26)\min\{n-5/2,0.90n-0.60\}+\tfrac52(n-2)-\tfrac32C_n .
\]
If $\mathsf{cd}_W\ge2$, replacing $\mathsf{cd}_W$ by $2$ in the last
term of \eqref{eq:finite-comparison} gives the lower bound
\[
 (0.60n+0.26)B-d_{\mathrm{fin}}/2+1-C_n/2
 \ge (0.60n+0.26)(0.70n-1/2)-0.35n+1-C_n/2.
\]
As a function of $d_{\mathrm{fin}}$, the left-hand side increases
up to $d_{\mathrm{fin}}=0.90n-0.10$. Beyond this point, the increase
in the first term relative to its value at $0.70n$ is
$(0.60n+0.26)(0.20n-0.10)$, whereas the decrease in the remaining
terms is at most $(0.30n-1)/2$, which is smaller for $n\ge10$.
After subtracting $C_n+0.054(n-1)^2$ from the two alternatives in
the first bound and from the second bound, respectively, we obtain
\[
 0.096n^2+0.243n-5.704,\ \ 
 0.036n^2+1.357n-5.210,\ \ 
 0.096n^2-1.035n+0.816 .
\]
At $n=10$, the three polynomials have values $6.326$, $11.960$
and $0.066$, respectively. Since each is increasing for $n\ge10$,
all three are positive throughout this range.
Since $3/56<0.054$, each case contradicts \eqref{eq:small-ambient-range}.
\end{proof}

\section{The critical incidence inequality and the main theorem}
\label{sec:closing}

Fix $\vect{\omega}\in\operatorname{Sys}(\set{A})$. For $1\le k\le n-1$,
let $d_{\mathrm{all}}(k)$ be the joint vector span dimension of all
components of $\operatorname{Zeros}(\vect{\omega})$ of dimension at least $k$,
taking $d_{\mathrm{all}}(k)=0$ if there are no such components.
For any tuple of $q_n$ marked points with independent squares,
the squares of the points lying on components of dimension at least $k$
belong to the symmetric square of this joint span. Their number is
therefore bounded above by
$m_{\mathrm{mark}}^{\mathrm{ub}}(k)\eqdef\min\{q_n,N_2(d_{\mathrm{all}}(k))\}$.
We call a component with vector span $\set{W}$ \emph{wide} if $d_W>n/2$.

\begin{proposition}[A bound in terms of the spans of the components]\label{thm:all-large}
For $n\ge9$ and every $\vect{\omega}\in\operatorname{Sys}(\set{A})$, we have
\begin{equation}\label{eq:marked-necessary}
 \sum_{k=1}^{n-1}m_{\mathrm{mark}}^{\mathrm{ub}}(k)-\mathsf{cd}_K(\vect{\omega})<n/3 .
\end{equation}
\end{proposition}
\begin{proof}
Suppose that \eqref{eq:marked-necessary} fails. Since the right-hand
side is positive and $\mathsf{cd}_K(\vect{\omega})\ge0$, the zero set
has a positive-dimensional component. Let $d_{\max}$ denote the largest
dimension of such a component. Since the terms with $k>d_{\max}$ vanish,
we have
\[
 \mathsf{cd}_K(\vect{\omega})+n/3
 \le\sum_{k=1}^{n-1}m_{\mathrm{mark}}^{\mathrm{ub}}(k)
 \le q_nd_{\max}.
\]
Applying \eqref{eq:cost} to a component of dimension $d_{\max}$
and using \eqref{eq:critical-deficit}, we obtain
\[
 \frac{A_n(d_{\max})}{d_{\max}}\le
 \frac{\mathsf{cd}_K(\vect{\omega})}{d_{\max}}<q_n\le\frac{n(n+3)}6 .
\]
By \eqref{eq:component-dimension-cost}, the ratio
$A_n(t)/t=(t+1)(3n+1-t)/6$ is increasing on the real interval $[1,n]$.
Its value at $2n/5$ exceeds $n(n+3)/6$, so we obtain $d_{\max}<2n/5$.

\smallskip\noindent\textit{Ordering the components and adding their codimensions.}
Process the positive-dimensional components in nonincreasing order
of dimension, taking those with larger spans first whenever the
dimensions agree. Start with the zero subspace. If the next component
is wide, denote it by $\set{Y}$ and stop. Otherwise, retain it if and
only if it enlarges the joint span, and update the span accordingly.
Stop when the joint span has dimension at least $n/2$ or when
the list is exhausted.

Let $m$ be the number of retained components. For $1\le i\le m$,
let $d_{\mathrm{comp},i}$ and $\set{W}_i$ denote the dimension and
vector span of the $i$th retained component, respectively.
Starting with $\set{U}_0=0$ and $d_{U,0}=0$, set
\[
 \set{U}_i\eqdef\sum_{j=1}^i\set{W}_j,\ 
 d_{U,i}\eqdef\dim\set{U}_i,\ 
 \Delta d_{U,i}\eqdef d_{U,i}-d_{U,i-1},\ 
 P_i\eqdef\Delta d_{U,i}\,d_{\mathrm{comp},i}
 \left(\frac n2-\frac{d_{\mathrm{comp},i}-1}{6}\right).
\]
For $0\le i\le m$, define
\[
 K_i\eqdef\overline{K\bigl(\set{W}_1,\ldots,\set{W}_i,
            \operatorname{res}_{\set{U}_i}(\vect{\omega})\bigr)}.
\]
At $i=0$, the list of spans is empty and the restriction is zero,
so $K_0=K$. For $1\le i\le m$, the spans $\set{W}_1,\ldots,\set{W}_i$
determine $\set{U}_{i-1}\subseteq\set{U}_i$. Restricting the prescribed
values on $\set{U}_i$ to $\set{U}_{i-1}$ therefore gives $K_{i-1}\subseteq K_i$.
Since the prescribed data are defined over $K_i$, we may choose
$\vect{\eta}_i$ generic over $K_i$ in $\operatorname{Fib}(\set{U}_i)$.
Since this fiber lies in $\operatorname{Fib}(\set{U}_{i-1})$, the
previous restrictions are preserved. Moreover, $\vect{\eta}_i$ and
$\vect{\omega}$ agree on $\set{U}_i$, so the $i$th retained component
is an integral subvariety of $\operatorname{Zeros}(\vect{\eta}_i)$
with vector span $\set{W}_i$. This suffices for \eqref{eq:half-price},
even if the subvariety ceases to be a component. Indeed, we have
$d_{U,i-1},\dim\set{W}_i\le n/2$ and
$\dim\set{W}_i-\dim(\set{W}_i\cap\set{U}_{i-1})=\Delta d_{U,i}>0$.

Over $K_{i-1}$, the pair $(\set{W}_i,\vect{\eta}_i)$ determines
$\set{U}_i=\set{U}_{i-1}+\set{W}_i$ and
$\operatorname{res}_{\set{U}_i}(\vect{\omega})
=\operatorname{res}_{\set{U}_i}(\vect{\eta}_i)$.
Thus $\overline{K_{i-1}(\set{W}_i,\vect{\eta}_i)}
=\overline{K_i(\vect{\eta}_i)}$.
Since $\vect{\eta}_i$ is generic in the fiber over $K_i$, we have
$\tau_{K_i}(\vect{\eta}_i)=\dim\operatorname{Fib}(\set{U}_i)$.
Applying \eqref{eq:tower} and then \eqref{eq:half-price}, we obtain
\[
 \operatorname{trdeg}_{K_{i-1}}K_i+\dim\operatorname{Fib}(\set{U}_i)
 =\tau_{K_{i-1}}(\set{W}_i,\vect{\eta}_i)
 \le \dim\operatorname{Fib}(\set{U}_{i-1})-P_i .
\]
For the original system $\vect{\omega}$, each $\set{W}_i$ is defined
over $\overline{K(\vect{\omega})}$ by \cref{subsec:families}.
Hence $K_i\subseteq\overline{K_{i-1}(\vect{\omega})}$, and
\eqref{eq:tower} gives
$\tau_{K_{i-1}}(\vect{\omega})-\tau_{K_i}(\vect{\omega})
=\operatorname{trdeg}_{K_{i-1}}K_i$.
By the definition of relative codimension and the preceding
inequality, we obtain
\[
 \mathsf{cd}_{K_{i-1},\set{U}_{i-1}}(\vect{\omega})
   -\mathsf{cd}_{K_i,\set{U}_i}(\vect{\omega})
   =\dim\operatorname{Fib}(\set{U}_{i-1})-\dim\operatorname{Fib}(\set{U}_i)
          -\operatorname{trdeg}_{K_{i-1}}K_i\ge P_i .
\]
Summing over $i$ cancels the intermediate codimensions. Since
$\mathsf{cd}_{K_0,\set{U}_0}(\vect{\omega})=\mathsf{cd}_K(\vect{\omega})$,
we obtain
\begin{equation}\label{eq:prefix-cost}
 \mathsf{cd}_K(\vect{\omega})\ge
 \sum_{i=1}^m P_i+\mathsf{cd}_{K_m,\set{U}_m}(\vect{\omega}).
\end{equation}
When $m=0$, the sum is empty and the relative codimension equals
$\mathsf{cd}_K(\vect{\omega})$.

For $1\le k\le n-1$, set
$d_{\mathrm{pre}}(k)\eqdef\sum_{i:\,d_{\mathrm{comp},i}\ge k}\Delta d_{U,i}$.
Counting each increment $\Delta d_{U,i}$ once for each level
$1\le k\le d_{\mathrm{comp},i}$, we obtain
\begin{equation}\label{eq:span-level-sum}
 \sum_{i=1}^m d_{\mathrm{comp},i}\Delta d_{U,i}
 =\sum_{k=1}^{n-1}d_{\mathrm{pre}}(k).
\end{equation}

Suppose that no wide component was selected. If $d_{\mathrm{pre}}(k)<n/2$,
the procedure considered every component of dimension at least $k$.
Each omitted component of dimension at least $k$ had its span contained
in the joint span at that step. Hence we have
$d_{\mathrm{pre}}(k)=d_{\mathrm{all}}(k)$.
In this range, we have
\[
 m_{\mathrm{mark}}^{\mathrm{ub}}(k)
 \le N_2(d_{\mathrm{pre}}(k))
 \le (n/3+1)d_{\mathrm{pre}}(k).
\]
For $d_{\mathrm{pre}}(k)\ge n/2$, we obtain the same upper bound from
$m_{\mathrm{mark}}^{\mathrm{ub}}(k)\le q_n\le n(n+3)/6$.
Since $d_{\mathrm{comp},i}\le\dim\set{W}_i-1\le n/2-1$ and $n\ge9$, we have
\[
 \frac n2-\frac{d_{\mathrm{comp},i}-1}{6}\ge\frac{5n}{12}+\frac13\ge\frac n3+1 .
\]
Summing over $k$ and applying \eqref{eq:span-level-sum} and
\eqref{eq:prefix-cost}, we obtain
\[
 \sum_{k=1}^{n-1}m_{\mathrm{mark}}^{\mathrm{ub}}(k)
 \le(n/3+1)\sum_{i=1}^{m}d_{\mathrm{comp},i}\Delta d_{U,i}
 \le\sum_{i=1}^{m}P_i\le\mathsf{cd}_K(\vect{\omega}),
\]
contrary to our assumption.

\smallskip\noindent\textit{Two estimates for the wide component.}
Thus the procedure stops at a wide component $\set{Y}$ while the
joint span still has dimension $d_{U,m}<n/2$.
Let $d_Y$, $d_W$ and $w_{\set{Y}}$ denote its dimension,
the dimension of its vector span and its quadratic width, respectively.
By the ordering within each dimension, every retained component has
dimension strictly greater than $d_Y$. We use $\varepsilon_n=1/n$ and
the notation of \eqref{eq:normalized-dimensions} for this component.

Since $d_W>n/2>d_{U,m}$, we have $\set{W}\not\subseteq\set{U}_m$.
Choose a general flag over $K_m$ as in \cref{lem:curve-jets}, with
the full restriction to $\set{U}_m$ fixed.
At the $i$th cut, the variety before restriction has dimension
$d_Y-i+1$. Every quadric on $\set{H}_i$ vanishing on
$\set{U}_m\cap\set{H}_i$ extends to a quadric on $\set{H}_{i-1}$
vanishing on $\set{U}_m\cap\set{H}_{i-1}$, by the linear extension
argument in the proof of \cref{lem:curve-jets}.
For $1\le i\le d_Y$, iterating \eqref{eq:subspace-width-cut} gives
\[
 \frac{w_i^{\rm rel}}{d_Y-i+1}
 \ge\frac{w_{i-1}^{\rm rel}}{d_Y-i+2}-\frac12
 \ge\frac{w_0^{\rm rel}}{d_Y+1}-\frac i2 .
\]
Multiply by $d_Y-i+1$ and sum over $i=1,\ldots,d_Y$. Since
$w_0^{\rm rel}\ge w_{\set{Y}}-N_2(d_{U,m})$ by \eqref{eq:flag-widths}
and $\sum_{i=1}^{d_Y}i(d_Y-i+1)=\binom{d_Y+2}{3}$, combining the
result with \eqref{eq:relative-section-steps} gives
\begin{equation}\label{eq:wide-relative-bounds}
 \mathsf{cd}_{K_m,\set{U}_m}(\vect{\omega})
 \ge\sum_{i=1}^{d_Y}w_i^{\rm rel}
 \ge\max\left\{d_Yn\widehat d_{\mathrm{avg}},
 \ \frac{d_Y}{2}\bigl(w_{\set{Y}}-N_2(d_{U,m})\bigr)
 -\frac12\binom{d_Y+2}{3}\right\}.
\end{equation}

To compare the two bounds with \eqref{eq:normalized-component}, set
$\widehat{\mathsf{cd}}_{\mathrm{rel}}\eqdef
\mathsf{cd}_{K_m,\set{U}_m}(\vect{\omega})/(d_Yn^2)$.
We claim that at least one of the following two pairs of inequalities holds.
\begin{equation}\label{eq:wide-alternatives}
\begin{array}{lll}
\mathrm{(A)}&
\widehat{\mathsf{cd}}_{\mathrm{abs}}\ge0.215,&
\widehat{\mathsf{cd}}_{\mathrm{rel}}\ge0.3\varepsilon_n,\\[2pt]
\mathrm{(B)}&
\widehat{\mathsf{cd}}_{\mathrm{abs}}\ge\widehat C_n,&
2\widehat{\mathsf{cd}}_{\mathrm{rel}}\ge
0.15-\dfrac{3d_{U,m}(d_{U,m}+1)+(d_Y+1)(d_Y+2)}{6n^2}.
\end{array}
\end{equation}
Since $2d_W\ge n+1$ and $d_Y<2n/5$, the first term in the
maximum in \eqref{eq:wide-relative-bounds} gives
$\widehat{\mathsf{cd}}_{\mathrm{rel}}\ge
\varepsilon_n\widehat d_{\mathrm{avg}}>0.3\varepsilon_n$.
If $\widehat{\mathsf{cd}}_{\mathrm{abs}}\ge0.215$, this proves (A).
Suppose, therefore, that $\widehat{\mathsf{cd}}_{\mathrm{abs}}<0.215$.
The lower bound in \eqref{eq:normalized-component} is concave in
$\widehat d_{\mathrm{avg}}$. At $d_W=n/2$, it equals
$1/4-(d_Y^2-1)/(6n^2)>0.215$, and at $\widehat d_{\mathrm{avg}}=0.68$,
it is at least $0.68\cdot0.32>0.215$. By concavity, the bound exceeds
$0.215$ throughout the interval between these endpoints. Since $d_W>n/2$,
it follows that $\widehat d_{\mathrm{avg}}>0.68$. In particular, we have
$d_W>3n/5$, so \cref{thm:absolute-wide} and \eqref{eq:wide-thresholds}
give $\widehat{\mathsf{cd}}_{\mathrm{abs}}\ge\widehat C_n$.

To prove the second inequality in (B), we first show that
$w_{\set{Y}}>0.15n^2$. Otherwise, apply
\cref{lem:gram-smooth}\ref{item:gram-component} to $\vect{\omega}$ over
$K$ with $n'=N=n$, $\ell=d_Y+1$, $X=0.55n$ and $B=0.68n$.
The contraction ranks follow from \cref{lem:cuts}\ref{item:cut-products},
and \eqref{eq:cut-width-lower} gives $w_{\set{Y}}\ge(d_Y+1)(d_W-d_Y/2)>8$.
The assumed upper bound on $w_{\set{Y}}$ and the bound on
$\widehat d_{\mathrm{avg}}$ give $\sqrt{2w_{\set{Y}}}\le X\le0.6n$
and $B\le\min\{d_W-d_Y/2,3X/2\}$. Since $\ell-d_Y=1$, the width
term on the left of \eqref{eq:abs-gram} is $w_{\set{Y}}$.
Substituting these bounds into \eqref{eq:abs-gram}, using
$\Delta_{\mathrm{span}}\ge0$ and $w_{\set{Y}}\le0.15n^2$,
and dividing by $n^2$, we obtain
\[
 d_Y\widehat{\mathsf{cd}}_{\mathrm{abs}}
 \ge(d_Y+1)\cdot0.68\left(\frac12-\frac{0.55}{3}\right)
 -\frac3{56}-0.15>0.215d_Y.
\]
This contradicts $\widehat{\mathsf{cd}}_{\mathrm{abs}}<0.215$.
Using $w_{\set{Y}}>0.15n^2$ in the second term of the maximum
in \eqref{eq:wide-relative-bounds} and dividing by $d_Yn^2$ gives the remaining
inequality in (B), proving \eqref{eq:wide-alternatives}.

\smallskip\noindent\textit{Eliminating the higher levels.}
To compare the contribution of the levels above $d_Y$ with the
codimension in \eqref{eq:prefix-cost}, set
\[
 \rho_U\eqdef(d_{U,m}+1)\varepsilon_n,\ \ 
 \kappa_U\eqdef1-\rho_U/3+\varepsilon_n,\ \ 
 a_{n,Y}\eqdef\frac16+\frac{\varepsilon_n}{2}
                  -\frac{\varepsilon_n}{3d_Y}.
\]
For $k>d_Y$, every component of dimension at least $k$ has already
been considered. Thus we have
$d_{\mathrm{pre}}(k)=d_{\mathrm{all}}(k)\le d_{U,m}$, which gives
$m_{\mathrm{mark}}^{\mathrm{ub}}(k)\le(d_{U,m}+1)d_{\mathrm{pre}}(k)/2$.
For $1\le k\le d_Y$, every retained component contributes to the
joint span, and we use $m_{\mathrm{mark}}^{\mathrm{ub}}(k)\le q_n$.
Setting $D_{\mathrm{pre}}\eqdef\sum_{k>d_Y}d_{\mathrm{pre}}(k)$, we obtain
$\sum_{k=1}^{n-1}d_{\mathrm{pre}}(k)=d_Yd_{U,m}+D_{\mathrm{pre}}$.
Our assumption and \eqref{eq:critical-deficit} now give
\[
 \mathsf{cd}_K(\vect{\omega})
 \le d_Yq_n-n/3+\frac{d_{U,m}+1}{2}D_{\mathrm{pre}}
 \le d_Yn^2a_{n,Y}+\frac{n\rho_U}{2}D_{\mathrm{pre}} .
\]
If $d_{U,m}=0$, then we have $D_{\mathrm{pre}}=0$ and
$\widehat{\mathsf{cd}}_{\mathrm{abs}}\le a_{n,Y}$.
Since $n\ge9$, we have $a_{n,Y}<\widehat C_n$. Moreover, the bound
$d_Y<2n/5$ gives
$a_{n,Y}<1/6+\varepsilon_n/2-5\varepsilon_n^2/6\le103/486<0.215$.
This contradicts both alternatives in \eqref{eq:wide-alternatives}.

Hence at least one component was retained. Its dimension exceeds
$d_Y$, so its vector span has dimension at least $d_Y+2$.
Combining $d_{U,m}\ge d_Y+2$ with $2d_{U,m}\le n-1$ and $n\ge9$,
we obtain
\[
 4\varepsilon_n\le(d_Y+3)\varepsilon_n\le\rho_U
 \le(1+\varepsilon_n)/2\le5/9<\kappa_U.
\]
Since $d_{\mathrm{comp},i}\le d_{U,m}-1$, the coefficient
$n/2-(d_{\mathrm{comp},i}-1)/6$ in $P_i$ is at least $n\kappa_U/2$.
Substituting \eqref{eq:span-level-sum} into \eqref{eq:prefix-cost}, we obtain
\[
 \mathsf{cd}_K(\vect{\omega})-\mathsf{cd}_{K_m,\set{U}_m}(\vect{\omega})
 \ge\sum_{i=1}^m P_i\ge\frac{n\kappa_U}{2}(d_Yd_{U,m}+D_{\mathrm{pre}}).
\]
Subtracting $\rho_U/\kappa_U$ times the lower bound for
$\mathsf{cd}_K(\vect{\omega})-\mathsf{cd}_{K_m,\set{U}_m}(\vect{\omega})$
from the upper bound for $\mathsf{cd}_K(\vect{\omega})$ eliminates
$D_{\mathrm{pre}}$. Dividing by $d_Yn^2$ and using
$d_{U,m}/n=\rho_U-\varepsilon_n$, we obtain
\begin{equation}\label{eq:weighted-comparison}
 \Delta\eqdef
 \left(1-\frac{\rho_U}{\kappa_U}\right)\widehat{\mathsf{cd}}_{\mathrm{abs}}
 +\frac{\rho_U}{\kappa_U}\widehat{\mathsf{cd}}_{\mathrm{rel}}
 +\frac{\rho_U(\rho_U-\varepsilon_n)}{2}-a_{n,Y}\le0.
\end{equation}
Since $0<\rho_U<\kappa_U$, both codimensions have positive coefficients.
We may therefore substitute the lower bounds in either (A) or (B)
of \eqref{eq:wide-alternatives}.

In case \textup{(A)}, the inequality $(2d_Y-5)(d_Y-2)\ge0$ holds
for every integer $d_Y\ge1$. Together with
$\rho_U\ge(d_Y+3)\varepsilon_n$, it gives
$a_{n,Y}\le1/6+\rho_U/15$. Since
$\kappa_U=1-(\rho_U-3\varepsilon_n)/3$ and
$0\le\rho_U-3\varepsilon_n<1/2$, we have
$1\le1/\kappa_U\le1+0.4(\rho_U-3\varepsilon_n)$.
After dividing \eqref{eq:weighted-comparison} by $\rho_U$ and
substituting the bounds in (A), we use the upper bound for
$1/\kappa_U$ in $-0.215/\kappa_U$ and the lower bound in
$0.3\varepsilon_n/\kappa_U$. This gives
\[
 \frac{\Delta}{\rho_U}\ge
 \frac{0.215-1/6}{\rho_U}+0.414\rho_U-0.215-\frac1{15}+0.058\varepsilon_n>0 .
\]
Indeed, the arithmetic--geometric mean inequality bounds the sum of
the first two terms below by $2\sqrt{(0.215-1/6)\cdot0.414}$, and
\[
 4(0.215-1/6)\cdot0.414-(0.215+1/15)^2
 =\frac{1267}{1800000}>0.
\]

In case \textup{(B)}, we use the identity
$2(\widehat C_n-a_{n,Y})=2/75-\varepsilon_n/10
+2\varepsilon_n/(3d_Y)$.
Since $d_Y\le d_{U,m}-2$ and $\rho_U=(d_{U,m}+1)\varepsilon_n$, we have
$(d_Y+1)(d_Y+2)\varepsilon_n^2
\le(\rho_U-2\varepsilon_n)(\rho_U-\varepsilon_n)$.
Substituting the bounds in (B) into \eqref{eq:weighted-comparison}
and multiplying by $2\kappa_U/\rho_U$, we obtain
\[
 \begin{aligned}
 \frac{2\kappa_U\Delta}{\rho_U}
 &\ge \frac{2\kappa_U(\widehat C_n-a_{n,Y})}{\rho_U}-0.21-0.9\varepsilon_n
 +(\rho_U-\varepsilon_n)(1-\rho_U+4\varepsilon_n/3)\\
 &\ge \frac{2}{75\rho_U}+\rho_U-\rho_U^2-0.219
 -\frac{\varepsilon_n}{\rho_U}
 \left(0.1+\frac{28\rho_U}{15}-2\rho_U^2-\frac{0.54}{d_Y}\right).
 \end{aligned}
\]
For the second inequality, we use $4\varepsilon_n\le\rho_U$ to obtain
$(\rho_U-\varepsilon_n)(1-\rho_U+4\varepsilon_n/3)
\ge\rho_U-\rho_U^2-\varepsilon_n+2\rho_U\varepsilon_n$.
Since $\rho_U\le5/9$, we also have
$2\kappa_U(\widehat C_n-a_{n,Y})\ge
(1-\rho_U/3)(2/75-\varepsilon_n/10)+0.54\varepsilon_n/d_Y$.
The first three terms in the second lower bound satisfy
\[
 \frac{2}{75\rho_U}+\rho_U-\rho_U^2
 =0.28+\frac{(0.6-\rho_U)(\rho_U-0.2)^2+1/375}{\rho_U}>0.28 .
\]
Completing the square gives $0.1+28\rho_U/15-2\rho_U^2\le241/450<0.54$.
The term in parentheses is thus at most $0.54(1-1/d_Y)$. Since this
is nonnegative and $\varepsilon_n/\rho_U\le1/(d_Y+3)$, the correction
term is at most
\[
 \frac{0.54(d_Y-1)}{d_Y(d_Y+3)}
 =0.06-\frac{0.06(d_Y-3)^2}{d_Y(d_Y+3)}\le0.06.
\]
We therefore obtain $2\kappa_U\Delta/\rho_U>0.28-0.219-0.06=0.001$.
Both cases contradict \eqref{eq:weighted-comparison}.
\end{proof}

\begin{proof}[Proof of \cref{thm:main}]
For $n\le8$, the assertion follows from \cref{prop:small-ranks}.
For $n\ge9$, take $Z=([\vect{z}_i])_{i=1}^{q_n}$ and
$\vect{\omega}$ as in \eqref{eq:critical-incidence}. For each $i$,
choose a component $\set{Y}^{(i)}$ of $\operatorname{Zeros}(\vect{\omega})$
through $[\vect{z}_i]$.
Set $K_\omega\eqdef\overline{\CC(\vect{\omega})}$. The product of
these components is defined over $K_\omega$ and contains $Z$, so its
dimension bounds $\tau_{K_\omega}(Z)$. At each level $k$, independence
of the marked squares bounds the number of indices with
$\dim\set{Y}^{(i)}\ge k$ by $m_{\mathrm{mark}}^{\mathrm{ub}}(k)$, even
when components coincide. Counting by levels, we obtain
\[
 \tau_{K_\omega}(Z)\le\sum_{i=1}^{q_n}\dim\set{Y}^{(i)}
 =\sum_{k=1}^{n-1}\#\{i\mid\dim\set{Y}^{(i)}\ge k\}
 \le\sum_{k=1}^{n-1}m_{\mathrm{mark}}^{\mathrm{ub}}(k).
\]
Applying \eqref{eq:tower} over $\CC$ and then \eqref{eq:marked-necessary}
of \cref{thm:all-large} with $K=\CC$, we conclude that
\[
 \tau_\CC(\vect{\omega},Z)-\dim\operatorname{Sys}(\set{A})
 =\tau_{K_\omega}(Z)-\mathsf{cd}_\CC(\vect{\omega})<n/3.
\]
Thus \eqref{eq:critical-incidence} holds. The reduction in
\cref{subsec:families} gives \eqref{eq:bad-locus} and hence \eqref{eq:generic-ranks}.
\end{proof}

\section{Conclusions}
\label{sec:outlook}

In \cref{thm:main}, we prove that, for every $n\ge1$, a general tensor $\tens{S}\in\Sym^3(\CC^n)$ satisfies
$p_2(\tens{S})=s(\tens{S})=W_n$.
However, the methods developed in this paper do not directly
establish the remaining equality $\rk(\tens{S})=p_2(\tens{S})$
for a general third-order complex tensor $\tens{S}$ in generic question
\eqref{ques:generic-comon}.
The main difficulty lies in the structure of the third-mode
contractions.
Our argument relies on the fact that a partially symmetric
decomposition of length $k$ places all third-mode contractions
in the span of the same $k$ squares.
In an unrestricted CP decomposition of length $k$,
the symmetry of $\tens{S}$ forces the skew-symmetric parts of the
tensor products $\vect{a}_i^{(1)}\otimes\vect{a}_i^{(2)}$
to cancel in every third-mode contraction.
Our argument does not show how to deduce from these cancellations
that all such contractions lie in the span of a common set
of $k$ squares.

\medskip
\noindent\textbf{Acknowledgments.} 
The author acknowledges the assistance of ChatGPT 6 Astra throughout the mathematical development and preparation of this manuscript. 
The author takes full responsibility for the content of this paper. 
This work was supported by the Guangdong Basic and Applied Basic
Research Foundation (2026A1515050001, 2026A1515010188).

% Keep words and identifiers intact in bibliography links.
\def\UrlBreaks{\do\/\do\.\do\_\do\-\do\=}
\mathchardef\UrlBreakPenalty=900
\mathchardef\UrlBigBreakPenalty=900
\bibliographystyle{siamplain}
\bibliography{ReferenceTensor}

\end{document}